\documentclass[11pt,a4paper]{article}
\usepackage[utf8]{inputenc}
\usepackage[T1]{fontenc}
\usepackage{lmodern}
\usepackage{amsmath,amssymb,amsthm}
\usepackage[margin=2.5cm]{geometry}
\usepackage{booktabs,longtable}
\usepackage{enumitem}
\usepackage[hidelinks]{hyperref}
\newtheorem{theorem}{Theorem}
\newtheorem{lemma}[theorem]{Lemma}
\newtheorem{proposition}[theorem]{Proposition}
\newtheorem{corollary}[theorem]{Corollary}
\theoremstyle{definition}
\newtheorem{definition}[theorem]{Definition}
\newtheorem{remark}[theorem]{Remark}
\DeclareMathAlphabet{\matheu}{U}{eus}{m}{n}
\newcommand{\NN}{\matheu{N}}
\newcommand{\Z}{\mathbb{Z}}
\newcommand{\Q}{\mathbb{Q}}
\newcommand{\F}{\mathbb{F}}
\newcommand{\Rad}{\operatorname{Rad}}

\begin{document}

\begin{center}
{\Large\bfseries The number of isomorphism classes of\\[2pt] generalized quaternion rings over $\Z_n$\par}
\vspace{1.2em}
{\large P.~Fortuny Ayuso$^{1}$,\quad J.~M.~Grau Ribas$^{1,*}$,\quad A.~M.~Oller-Marcén$^{2}$,\quad R.~Sánchez Galán$^{3}$\par}
\vspace{0.8em}
{\small
$^{1}$Departamento de Matemáticas, Universidad de Oviedo, Oviedo, Spain\\
$^{2}$Centro Universitario de la Defensa de Zaragoza, Zaragoza, Spain\\
$^{3}$Independent researcher, Spain\\[2pt]
$^{*}$Corresponding author\\[2pt]
E-mails: \texttt{fortunypedro@uniovi.es}, \texttt{grau@uniovi.es}, \texttt{oller@unizar.es}, \texttt{raulastur@gmail.com}\par}
\end{center}

\begin{abstract}
For $n\ge2$ and $a,b\in\Z_n$, let $H(a,b)=\left(\frac{a,b}{\Z_n}\right)$ be the generalized quaternion ring: the free $\Z_n$-module with basis $1,i,j,ij$ and multiplication $i^2=a$, $j^2=b$, $ij=-ji$. Let $\NN(n)$ be the number of ring isomorphism classes among these $n^2$ rings. It is known that $\NN(n)=\prod_i(2e_i^2+2)$ when $n=\prod_ip_i^{e_i}$ is odd. We complete the computation for every $n$ by determining $\NN(2^k)$. Its first values are $1,7,16,32,56,90$ and $138$ for $k=1,\dots,7$, and $\NN(2^k)=8k^2-60k+166$ for $k\ge7$. Since $\NN$ is multiplicative, this determines $\NN(n)$ for all $n$.

The proof reduces the problem to the classification of the ternary quadratic forms $\langle a,b,-ab\rangle$ modulo $2^k$ and groups the rings into families according to the 2-adic valuations of $a$ and $b$. In each family, explicit moves give an upper bound and elementary invariants give the lower bound. A Hensel-type lifting lemma shows that, when passing from $2^k$ to $2^{k+1}$, new classes only appear in the families with $\max(\nu_2(a),\nu_2(b))\ge k-2$, and counting them yields the formula by induction. The proof can be checked by hand through explicit certificates; a computer program provides an additional check.
\end{abstract}



\section{Introduction}

Quaternion rings over commutative rings generalize Hamilton's algebra and have been studied from several points of view; see, for instance, \cite{GL,V}. Over $\Z_n=\Z/n\Z$, for $a,b\in\Z_n$ one considers
\[
H(a,b)=\left(\frac{a,b}{\Z_n}\right)=\Z_n\oplus\Z_n\, i\oplus\Z_n\, j\oplus\Z_n\, ij,\qquad i^2=a,\ j^2=b,\ ij=-ji,
\]
and the natural problem is to determine the number $\NN(n)$ of ring isomorphism classes among the $n^2$ rings $H(a,b)$.

In \cite{GMO15} the structure of $H(a,b)$ over $\Z_n$ was studied when $a$ and $b$ are units, and in \cite{GMO18} these rings were classified for odd $n$: over $\Z_{p^e}$, with $p$ an odd prime, there are $2e^2+2$ classes, and by the Chinese remainder theorem $\NN(n)=\prod_i(2e_i^2+2)$ if $n=\prod_ip_i^{e_i}$ is odd. Related counting problems over other finite rings were considered in \cite{GMO22}, and quaternion rings over $\Z_4$ also appear in \cite{GOS23}. The case of even $n$, which reduces to powers of 2, remained open. It is more delicate: 2 is not invertible, and truncation phenomena appear when $a$ or $b$ is divisible by a power of 2 close to $2^k$.

\begin{theorem}[Main theorem]\label{teo:principal}
Let $n=2^k m$ with $m=\prod_ip_i^{e_i}$ odd. Then $\NN(n)=\NN(2^k)\prod_i(2e_i^2+2)$, where $\NN(1)=1$,
\[
\NN(2^k)=1,\ 7,\ 16,\ 32,\ 56,\ 90\quad(k=1,\dots,6),\qquad \NN(2^k)=8k^2-60k+166\quad(k\ge7).
\]
Equivalently, for $k\ge7$ the values of $\NN(2^k)$ are those determined by $\NN(2^7)=138$ and the recurrence $\NN(2^{k+1})=\NN(2^k)+16k-52$.
\end{theorem}

\paragraph{Strategy.} For $k\ge2$, $H(a,b)\cong H(c,d)$ over $\Z_{2^k}$ if and only if the ternary forms $\langle a,b,-ab\rangle$ and $\langle c,d,-cd\rangle$ are isometric (Theorem~\ref{teo:A}). We write $a=2^su$ and $b=2^rv$ with $u,v$ odd and $s\le r$, and group the rings into \emph{families} according to $(s,r)$; different families do not mix except in one case (Proposition~\ref{prop:familias}). The guiding thread is the three parameters
\[
s,\qquad d=r-s,\qquad t=k-r,
\]
truncated at 3. Two different phenomena must be separated. On the one hand, explicit moves, which only depend on these truncated parameters, give an \emph{upper bound} for the number of classes in each family (Section~\ref{sec:sup}). On the other hand, elementary invariants show that there are no further identifications: this is the \emph{lower bound} (Section~\ref{sec:bloques}). Only together do they show that the number of classes depends only on the truncated parameters; its values for the 47 possible types are collected in Table~\ref{tab:regla}. A Hensel-type lifting lemma (Lemma~\ref{lem:lev}) shows that, when passing from $2^k$ to $2^{k+1}$, only the families with $t\le2$ change. The recurrence follows, and its increment $16k-52$ has a simple reading: each valuation $s$ contributes 16 new classes, except at the boundaries $s\le2$ and $r-s\le2$, which subtract 26 each.

The finite computations are collected as certificates in the Appendix.

\section{Preliminaries}

\paragraph{Notation.} Let $R=\Z_{2^k}$. For nonzero $x\in R$, $\nu_2(x)$ is the 2-adic valuation of any representative, and $\nu_2(0)=k$. We write $a=2^su$, $b=2^rv$ with $u,v$ odd, assume $s\le r$ (Lemma~\ref{lem:unidades}), and set $d=r-s$, $t=k-r$ and $\bar x=\min(x,3)$. The \emph{family} $F_k(s,r)$ is the set of pairs with these valuations, and $\NN_k(s,r)$ is its number of isomorphism classes.

To each pair we associate the ternary form $Q=Q_{a,b}$ on $R^3$, its bilinear form $B$, the auxiliary form $Q^*$ and the Gram matrix $G$:
\[
Q(x)=a x_1^2+b x_2^2-ab\,x_3^2,\quad B(x,y)=a x_1y_1+b x_2y_2-ab\,x_3y_3,\quad Q^*(w)=-b\,w_1^2-a\,w_2^2+w_3^2,\quad G=\operatorname{diag}(a,b,-ab).
\]
We identify $x\in R^3$ with the pure quaternion $x_1i+x_2j+x_3ij$. A direct computation in $H(a,b)$ gives, for pure $x,y$,
\[
x^2=Q(x),\qquad xy=B(x,y)+D(x\times y),\qquad D=\operatorname{diag}(-b,-a,1),
\]
and in particular $xy+yx=2B(x,y)$. Note that $Q(x+y)=Q(x)+Q(y)+2B(x,y)$: the cross terms of $Q$ are $2B$, not $B$.

\begin{lemma}[Multiplicativity]\label{lem:mult}
If $m$ and $n$ are coprime, then $\NN(mn)=\NN(m)\NN(n)$.
\end{lemma}
\begin{proof}
By the Chinese remainder theorem, $\Z_{mn}\cong\Z_m\times\Z_n$, the pairs $(a,b)$ modulo $mn$ correspond bijectively to couples of pairs modulo $m$ and modulo $n$, and $H(a,b)\cong H_m\times H_n$. A ring isomorphism $\varphi\colon H_m\times H_n\to H'_m\times H'_n$ is additive and preserves $\{x:mx=0\}=H_m\times0$, because $m$ is invertible modulo $n$; likewise it preserves $0\times H_n$. Hence $\varphi=\varphi_m\times\varphi_n$, and the classes over $\Z_{mn}$ are the pairs of classes over $\Z_m$ and $\Z_n$.
\end{proof}

By Lemma~\ref{lem:mult} and \cite{GMO18}, Theorem~\ref{teo:principal} reduces to computing $\NN(2^k)$.

\begin{remark}[$k=1$]\label{obs:k1}
Over $\Z_2$, $H(a,b)$ is commutative and, replacing $i$ by $i+1$ if $a=1$ and $j$ by $j+1$ if $b=1$, all of them are isomorphic to $\F_2[x,y]/(x^2,y^2)$. Hence $\NN(2)=1$.
\end{remark}

\section{The isomorphism criterion}

\begin{lemma}[Reduction]\label{lem:red}
Let $k\ge2$. Then $H(c,d)\cong H(a,b)$ if and only if there exist $x,y\in R^3$ with
\[
Q(x)=c,\qquad Q(y)=d,\qquad 2B(x,y)=0,\qquad Q^*(x\times y)\ \text{odd},
\]
where $Q=Q_{a,b}$. In that case, $i\mapsto x$, $j\mapsto y$ defines an isomorphism.
\end{lemma}
\begin{proof}
A unital homomorphism $\varphi\colon H(c,d)\to H(a,b)$ is determined by $X=\varphi(i)$ and $Y=\varphi(j)$; it exists exactly when $X^2=c$, $Y^2=d$ and $XY=-YX$, and it is bijective exactly when $1,X,Y,XY$ is a basis. Write $X=x_0+x$, $Y=y_0+y$ with $x,y$ pure.
\begin{enumerate}
\item If $1,X,Y,XY$ is a basis, then $x\not\equiv0\pmod 2$. Since $X^2=x_0^2+Q(x)+2x_0x$ must be a scalar, $2x_0x=0$; hence $x_0\in\{0,2^{k-1}\}$ and $x_0^2=0$ (because $k\ge2$). Thus $X^2=Q(x)$, and likewise for $Y$.
\item $XY+YX=2x_0y_0+2x_0y+2y_0x+2B(x,y)=2B(x,y)$, because $2x_0=2y_0=0$.
\item The imaginary part of $XY$ is $D(x\times y)+x_0y+y_0x\equiv D(x\times y)\pmod 2$. Therefore $1,X,Y,XY$ is a basis if and only if $\det[x;y;D(x\times y)]=(x\times y)^TD(x\times y)=Q^*(x\times y)$ is odd.
\end{enumerate}
Conversely, given $x,y$ satisfying the four conditions, $X=x$ and $Y=y$ satisfy $X^2=c$, $Y^2=d$, $XY+YX=0$ and give a basis.
\end{proof}

\begin{lemma}[Planes]\label{lem:planos}
Let $\bar x,\bar y,\bar z$ be a basis of $\F_2^3$ and $\ell\in\F_2^3$ nonzero. There exist $\mu,\lambda\in\F_2$ such that $\ell\cdot\bigl((\bar x+\mu\bar z)\times(\bar y+\lambda\bar z)\bigr)=1$.
\end{lemma}
\begin{proof}
For $p,q\in\F_2^3$ we have $\ell\cdot(p\times q)=\det[p;q;\ell]$, which equals 1 if and only if $p,q$ are independent and $\ell\notin\langle p,q\rangle$. Let $P_{\mu\lambda}=\langle\bar x+\mu\bar z,\ \bar y+\lambda\bar z\rangle$. Each $P_{\mu\lambda}$ is a plane not containing $\bar z$, because $\bar x,\bar y,\bar z$ are independent. The four planes are distinct: if $P_{\mu\lambda}=P_{\mu'\lambda'}$ with $\mu\ne\mu'$, it would contain $(\bar x+\mu\bar z)-(\bar x+\mu'\bar z)=\bar z$; similarly for $\lambda$. Since $\F_2^3$ has 7 planes and 3 of them contain $\bar z$, the $P_{\mu\lambda}$ are exactly the 4 planes not containing it. If $\ell=\bar z$, none of them contains $\ell$. Otherwise, of the 3 planes containing $\ell$ one is $\langle\ell,\bar z\rangle$, so at most 2 of the $P_{\mu\lambda}$ contain $\ell$, and for the others $\ell\cdot(p\times q)=1$.
\end{proof}

\begin{theorem}\label{teo:A}
Let $k\ge2$. Then $H(c,d)\cong H(a,b)$ if and only if $Q_{c,d}$ and $Q_{a,b}$ are isometric over $\Z_{2^k}$, that is, there exists $M\in GL_3(\Z_{2^k})$ with $Q_{a,b}(M\xi)=Q_{c,d}(\xi)$ for all $\xi$.
\end{theorem}
\begin{proof}
($\Rightarrow$) Let $x,y$ be as in Lemma~\ref{lem:red} and $\beta=B(x,y)$. Since $2\beta=0$, $\beta\in\{0,2^{k-1}\}$ and $\beta^2=0$. Let $z=xy-\beta=D(x\times y)$, which is pure. Since $yx=-xy$:
\[
Q(z)=z^2=(xy)^2-2\beta\,xy+\beta^2=xyxy=-x^2y^2=-cd,
\]
\[
2B(x,z)=xz+zx=x^2y+xyx-2\beta x=cy-cy=0,\qquad 2B(y,z)=yxy+xy^2-2\beta y=-dx+dx=0 .
\]
Let $M=[x\;y\;z]$. Since all cross terms of $Q$ are of the form $2B$,
\[
Q(\alpha x+\beta' y+\gamma z)=\alpha^2Q(x)+\beta'^2Q(y)+\gamma^2Q(z)+2\alpha\beta'B(x,y)+2\alpha\gamma B(x,z)+2\beta'\gamma B(y,z)=c\alpha^2+d\beta'^2-cd\gamma^2 .
\]
Moreover $\det M=Q^*(x\times y)$ is odd, so $M$ is invertible and $Q_{a,b}\circ M=Q_{c,d}$. (We do not claim that $M^TGM=\operatorname{diag}(c,d,-cd)$: the entries $B(x,y)$, etc., may equal $2^{k-1}$.)

($\Leftarrow$) Let $M=[x\;y\;z]$ with $Q_{a,b}\circ M=Q_{c,d}$. Evaluating at the basis vectors gives $Q(x)=c$, $Q(y)=d$, $Q(z)=-cd$; evaluating also at their pairwise sums, $2B(x,y)=2B(x,z)=2B(y,z)=0$. Hence $M^TGM=G'+E$, with $G'=\operatorname{diag}(c,d,-cd)$ and $E$ symmetric with zero diagonal, whose entries $B(x,y),B(x,z),B(y,z)$ lie in $\{0,2^{k-1}\}$; in particular $E_{ij}^2=0$. The third row of $\operatorname{adj}(M)$ is $x\times y$ and $\operatorname{adj}(G)=ab\,D$. Comparing the $(3,3)$ entries of $\operatorname{adj}(M^TGM)=\operatorname{adj}(M)\operatorname{adj}(G)\operatorname{adj}(M)^T$ we get
\begin{equation}\label{eq:adj}
ab\;Q^{*}(x\times y)\equiv cd-E_{12}^{2}= cd \pmod{2^{k}},
\end{equation}
and likewise with $(a,b)$ and $(c,d)$ interchanged, using $M^{-1}$.
\begin{enumerate}
\item If $ab\ne0$ and $cd\ne0$, the two versions of \eqref{eq:adj} give $\nu_2(cd)\ge\nu_2(ab)$ and $\nu_2(ab)\ge\nu_2(cd)$, so $\nu_2(ab)=\nu_2(cd)=m<k$, and dividing, $Q^*(x\times y)$ is a unit modulo $2^{k-m}$: it is odd.
\item We cannot have $ab\ne0=cd$: \eqref{eq:adj} with the roles exchanged would give $ab\equiv cd\cdot(\cdots)=0$. Nor can we have $cd\ne0=ab$.
\item If $ab=cd=0$, then $Q(z)=0$. For $\mu,\lambda\in\{0,1\}$, $x'=x+\mu z$ and $y'=y+\lambda z$ satisfy $Q(x')=Q(x)+\mu^2Q(z)+2\mu B(x,z)=c$, $Q(y')=d$ and $2B(x',y')=2B(x,y)+2\lambda B(x,z)+2\mu B(z,y)+2\mu\lambda Q(z)=0$. Modulo 2, $Q^*(w)\equiv\ell\cdot w$ with $\ell=(b,a,1)\ne0$, and by Lemma~\ref{lem:planos} some choice makes $Q^*(x'\times y')$ odd.
\end{enumerate}
In all three cases, Lemma~\ref{lem:red} gives the isomorphism.
\end{proof}

\section{The radical}

\begin{lemma}\label{lem:radical}
Let $Q$ be a quadratic form on $R^3$ with polar form $2B$, and let $\Rad(Q)=\{z:Q(z)=0,\ 2B(z,y)=0\ \forall y\}$.
\begin{enumerate}[label=(\alph*)]
\item $\Rad(Q)$ is a submodule of $R^3$, and its image $\overline{\Rad(Q)}$ in $\F_2^3$ is a subspace. We write $\rho(Q)=\dim_{\F_2}\overline{\Rad(Q)}$.
\item If $M$ is an isometry, $Q'=Q\circ M$, then $M\Rad(Q')=\Rad(Q)$. In particular $\rho$ is invariant, and so is the property that $x$ is \emph{primitive modulo the radical}, that is, $\bar x\notin\overline{\Rad(Q)}$.
\item If $Q=\langle\alpha_1,\alpha_2,\alpha_3\rangle$ is diagonal, then $\overline{\Rad(Q)}=\{\bar z:\bar z_i=0\text{ if }\nu_2(\alpha_i)\le k-2;\ \sum_{\nu_2(\alpha_i)=k-1}\bar z_i=0\}$, and $\rho(Q)=n_0+\max(n_1-1,0)$, where $n_0$ and $n_1$ are the numbers of coefficients of valuation $k$ (zero) and $k-1$, respectively.
\end{enumerate}
\end{lemma}
\begin{proof}
(a) If $z,z'\in\Rad(Q)$, then $Q(z+z')=Q(z)+Q(z')+2B(z,z')=0$, $Q(\lambda z)=\lambda^2Q(z)=0$, and $2B(\cdot,y)$ is linear. (b) $Q(Mz)=Q'(z)$ and $2B(Mz,My)=2B'(z,y)$, with $M$ bijective. (c) $2B(z,e_i)=2\alpha_iz_i=0$ forces $z_i\in2^{k-\nu_2(\alpha_i)-1}R$ if $\nu_2(\alpha_i)\le k-1$. If $\nu_2(\alpha_i)\le k-2$, then $z_i$ is even and $\alpha_iz_i^2$ has valuation $\ge2k-\nu_2(\alpha_i)-2\ge k$, that is, it vanishes. If $\nu_2(\alpha_i)=k-1$, $z_i$ is free and $\alpha_iz_i^2\equiv2^{k-1}\bar z_i$. If $\alpha_i=0$, $z_i$ is free and does not contribute. The condition $Q(z)=0$ becomes $\sum_{\nu_2(\alpha_i)=k-1}\bar z_i=0$.
\end{proof}

\section{Families}

\begin{lemma}\label{lem:unidades}
For $k\ge3$, $H(a,b)\cong H(at^2,b)\cong H(b,a)$ for every unit $t$, and the squares of units are the units $\equiv1\pmod8$. Therefore $u$ only matters modulo $2^{\min(3,k-s)}$ and $v$ modulo $2^{\min(3,k-r)}$, and $\NN_k(s,r)\le16$.
\end{lemma}
\begin{proof}
The maps $i\mapsto ti$, $j\mapsto j$ and $i\mapsto j$, $j\mapsto i$ satisfy the relations and send a basis to a basis. Every unit $w\equiv1\pmod8$ is a square, by Hensel's lemma for $2$-adic squares. Since $a=2^su$ is only defined modulo $2^k$, $u$ only matters modulo $2^{k-s}$, and up to squares modulo $2^{\min(3,k-s)}$; likewise for $v$. There are at most $4\cdot4$ choices.
\end{proof}

\begin{lemma}\label{lem:solap}
$H(2^{k-1},0)\cong H(2^{k-1},2^{k-1})$, via $i\mapsto i$, $j\mapsto i+j$.
\end{lemma}
\begin{proof}
Take $x=e_1$, $y=(1,1,0)$ for $Q=Q_{2^{k-1},0}$: $Q(y)=2^{k-1}$, $2B(x,y)=2^k=0$ and $Q^*(x\times y)=Q^*(e_3)=1$.
\end{proof}

\begin{proposition}\label{prop:familias}
Let $k\ge2$. Rings in different families are not isomorphic, except for those in $F_k(k-1,k-1)$ and $F_k(k-1,k)$, which form a single class. Consequently,
\[
\NN(2^k)=\sum_{0\le s\le r\le k}\NN_k(s,r)\;-\;1 .
\]
\end{proposition}
\begin{proof}
If $H(a,b)\cong H(c,d)$, the proof of Theorem~\ref{teo:A} gives $M^TGM=G'+E$ with $E\equiv0\pmod{2^{k-1}}$, so the Gram matrices are congruent modulo $2^{k-1}$ and their elementary divisors $2^s,2^r,2^{s+r}$, truncated at $2^{k-1}$, coincide. If $r<k-1$ this determines $(s,r)$. If $r\ge k-1$ and $s\le k-2$, the smallest divisor determines $s$, and it remains to separate $(s,k-1)$ from $(s,k)$. If $s=0$, \eqref{eq:adj} gives $\nu_2(ab)=\nu_2(cd)$ or $ab=cd=0$, whereas here $\nu_2(ab)=k-1$ against $ab=0$. If $1\le s\le k-2$, by Lemma~\ref{lem:radical}(c), $\rho(\langle2^su,2^{k-1}v,0\rangle)=1$ and $\rho(\langle2^su,0,0\rangle)=2$. What remains are $(k-1,k-1)$ and $(k-1,k)$, with one class each and identified by Lemma~\ref{lem:solap}, and $(k,k)$, the zero form, with $\rho=3$.
\end{proof}

\section{Upper bound: moves}\label{sec:sup}

\begin{lemma}[Binary move]\label{lem:bin}
Let $w_p,w_q$ be units, $\sigma_p\le\sigma_q$, $g=\sigma_q-\sigma_p$, $x$ odd and $y$ such that $w_p'=w_px^2+2^gw_qy^2$ is odd. Then $\langle 2^{\sigma_p}w_p,\,2^{\sigma_q}w_q\rangle\cong\langle 2^{\sigma_p}w_p',\,2^{\sigma_q}w_pw_qw_p'\rangle$ over $\Z_{2^k}$.
\end{lemma}
\begin{proof}
After factoring out $2^{\sigma_p}$, the basis $e_1'=xe_1+ye_2$, $e_2'=-2^gw_qy\,e_1+w_px\,e_2$ is orthogonal, $Q(e_1')=w_p'$, $Q(e_2')=2^gw_pw_qw_p'$, and its determinant is the unit $w_p'$.
\end{proof}

Applying it to two coordinates of $\langle a,b,-ab\rangle$, keeping the third one fixed and using $w^2\equiv1\pmod8$ for odd $w$, one obtains another form of type $\langle a',b',-a'b'\rangle$ up to squares and, by Theorem~\ref{teo:A}, an isomorphism between pairs in the same family. With $y^2\in\{1,4\}$ and discarding the choices with even result, the effect on $(u,v)$ modulo 8 is as follows.

\begin{lemma}[Moves]\label{lem:mov}
The following changes of $(u,v)$, with $5w\equiv w+4$ for odd $w$, give isomorphic rings:
\begin{itemize}
\item[\textbf{A}] (coordinates $b,-ab$): $v\mapsto v+4$ if $s\in\{0,2\}$; $v\mapsto v(1-2u)$ if $s=1$; trivial if $s\ge3$.
\item[\textbf{B}] (coordinates $a,-ab$): $u\mapsto u+4$ if $r\in\{0,2\}$; $u\mapsto u(1-2v)$ if $r=1$; trivial if $r\ge3$.
\item[\textbf{C}] (coordinates $a,b$): $(u,v)\mapsto(u+4,v+4)$ if $d\in\{0,2\}$; $(u,v)\mapsto(u+2v,\,v+2u)$ if $d=1$; trivial if $d\ge3$.
\item[\textbf{D}] if $s=0$ (exchange of $b$ and $-ab$): $v\mapsto-uv$.
\item[\textbf{S}] if $d=0$: $(u,v)\mapsto(v,u)$.
\end{itemize}
All of them are involutions modulo 8. Moreover, $u$ only matters modulo $2^{\min(3,d+t)}$ and $v$ modulo $2^{\min(3,t)}$.
\end{lemma}
\begin{proof}
Lemma~\ref{lem:bin} on $(b,-ab)$, with $\sigma_p=r$, $\sigma_q=s+r$, $g=s$, gives $v\mapsto v(1-2^suy^2)$; for $s=0$ only $y=2$ is valid and gives $v(1-4u)\equiv5v$; for $s=1$, $y=1$ gives $v(1-2u)$ and $y=2$ is trivial; for $s=2$, $y=1$ gives $5v$; for $s\ge3$ the factor is $\equiv1$. B is analogous with $(a,-ab)$ and $g=r$. On $(a,b)$, with $g=d$, one gets $(u+2^dvy^2,\ uv(u+2^dvy^2))\equiv(u+2^dvy^2,\ v+2^duy^2)$; for $d=0$ only $y=2$ is valid, for $d\in\{1,2\}$, $y=1$, and for $d\ge3$ it is trivial. D is the exchange of the coordinates $b$ and $-ab$, which have the same scale if $s=0$: it gives the pair $(u,-uv)$. S exchanges $i$ and $j$. That they are involutions is immediate: $(1-2u)^2\equiv1$, and applying C twice gives $(5u+4v,5v+4u)\equiv(u,v)$. The last assertion is Lemma~\ref{lem:unidades}.
\end{proof}

\begin{definition}
For $(s,d,t)$, let $R(\bar s,\bar d,\bar t)$ be the number of orbits of the moves A, B, C, D, S on the pairs $(u\bmod 2^{\min(3,d+t)},\ v\bmod 2^{\min(3,t)})$ of odd residues.
\end{definition}

By Lemma~\ref{lem:mov}, the moves only depend on $2^s$, $2^r$ and $2^d$ modulo 8, on whether $s=0$ or $d=0$, and on the precisions $\min(3,d+t)$ and $\min(3,t)$, all of which are determined by $(\bar s,\bar d,\bar t)$. Hence $R$ is well defined. Its values are in Table~\ref{tab:regla}, and the orbits, with certificates, in Table~\ref{tab:cert} of the Appendix.

\begin{table}[ht]
\centering
\begin{center}
\begin{minipage}{0.55\textwidth}
\centering
Families with $s<r$\\[4pt]
\begin{tabular}{cc|cccc}
\toprule
$\bar s$ & $\bar d$ & $\bar t=0$ & $\bar t=1$ & $\bar t=2$ & $\bar t=3$\\
\midrule
0 & 1 & -- & -- & -- & 2\\
0 & 2 & -- & -- & 3 & 3\\
0 & 3 & 4 & 4 & 6 & 6\\
1 & 1 & -- & -- & 1 & 2\\
1 & 2 & -- & 2 & 2 & 4\\
1 & 3 & 4 & 4 & 4 & 8\\
2 & 1 & -- & 1 & 4 & 4\\
2 & 2 & 2 & 2 & 4 & 4\\
2 & 3 & 4 & 4 & 8 & 8\\
3 & 1 & 1 & 1 & 4 & 8\\
3 & 2 & 2 & 2 & 4 & 8\\
3 & 3 & 4 & 4 & 8 & 16\\
\bottomrule
\end{tabular}
\end{minipage}%
\begin{minipage}{0.42\textwidth}
\centering
Diagonal families $s=r$\\[4pt]
\begin{tabular}{c|cccc}
\toprule
$\bar s$ & $\bar t=0$ & $\bar t=1$ & $\bar t=2$ & $\bar t=3$\\
\midrule
0 & -- & -- & -- & 2\\
1 & -- & -- & -- & 2\\
2 & -- & -- & 3 & 3\\
3 & 1 & 1 & 3 & 6\\
\bottomrule
\end{tabular}
\end{minipage}
\end{center}

\caption{The values $R(\bar s,\bar d,\bar t)$, with $\bar d=\min(r-s,3)$ and $\bar t=\min(k-r,3)$.}\label{tab:regla}
\end{table}

\begin{theorem}[Upper bound]\label{teo:B}
For every $k\ge4$ and every family, $\NN_k(s,r)\le R(\bar s,\bar d,\bar t)$.
\end{theorem}

This bound only depends on the truncated parameters, but that does not yet prove that the number of classes also depends only on them: the lower bound of Section~\ref{sec:bloques} is needed.

\section{Lifting}\label{sec:lev}

Reduction modulo $2^k$ sends each ring over $\Z_{2^{k+1}}$ to one over $\Z_{2^k}$ and preserves isomorphism. The following lemma controls the errors when lifting a solution of Lemma~\ref{lem:red}.

\begin{lemma}[Lifting of solutions]\label{lem:levsol}
Let $k\ge3$, $s\le r\le k-3$, $t=k-r$, and let $a',b',c',d'\in\Z_{2^{k+1}}$ with $\nu_2(a')=\nu_2(c')=s$ and $\nu_2(b')=\nu_2(d')=r$. Let $Q=Q_{a',b'}$ and let $x,y\in\Z_{2^{k+1}}^3$ satisfy
\[
Q(x)\equiv c',\quad Q(y)\equiv d',\quad 2B(x,y)\equiv0\pmod{2^k},\qquad Q^*(x\times y)\ \text{odd}.
\]
Then there exist $x'\equiv x$ and $y'\equiv y\pmod{2^{t-1}}$ satisfying the same conditions modulo $2^{k+1}$.
\end{lemma}
\begin{proof}
All the coefficients of $Q$ and of $2B$ are multiples of $2^s$. Write $Q=2^sQ_0$, $2B=2^s\cdot2B_0$, with $Q_0=\langle u,2^dv,-2^ruv\rangle$, $c'=2^sc_0$ and $d'=2^sd_0$, where $c_0$ is odd and $d_0=2^dv_0$ with $v_0$ odd. Let $K=k+1-s$, so that $K-1=d+t\ge3$. The hypotheses and the conclusion are equivalent to the errors
\[
E_x=Q_0(x)-c_0,\qquad E_y=Q_0(y)-d_0,\qquad E_{xy}=2B_0(x,y)
\]
being $\equiv0\pmod{2^{K-1}}$ (hypothesis) and $\equiv0\pmod{2^K}$ (conclusion). We make three successive corrections. After each one we indicate how the three errors change.

\emph{Step 0.} Since $Q_0(x)\equiv c_0\pmod 8$ is odd, there is an index $i\in\{1,2,3\}$ such that the coefficient $g_i$ of $Q_0$ and the coordinate $x_i$ are both odd (if $s=r=0$ it may be $i=3$). We fix one such index; the following steps only use that $g_ix_i$ is odd.

\emph{Step 1: $E_x$.} Replace $x$ by $\lambda x$, with $\lambda=1+2^{K-2}\varepsilon$ and $\varepsilon\in\{0,1\}$. Since $\lambda^2=1+2^{K-1}\varepsilon+2^{2K-4}\varepsilon^2$ and $2K-4\ge K$,
\[
E_x\mapsto \lambda^2Q_0(x)-c_0\equiv E_x+2^{K-1}\varepsilon\,Q_0(x)\pmod{2^K}.
\]
Since $Q_0(x)$ is odd, choosing $\varepsilon$ we get $E_x\equiv0\pmod{2^K}$. $E_y$ does not change, and $E_{xy}\mapsto\lambda E_{xy}=E_{xy}+2^{K-2}\varepsilon E_{xy}\equiv E_{xy}\pmod{2^K}$, because $E_{xy}\equiv0\pmod{2^{K-1}}$.

\emph{Step 2: $E_{xy}$.} Replace $y$ by $y+\delta e_i$, with $\delta=2^{K-2}\eta$ and $\eta\in\{0,1\}$. Then
\[
E_{xy}\mapsto E_{xy}+2\delta g_ix_i=E_{xy}+2^{K-1}\eta\,g_ix_i,\qquad
E_y\mapsto E_y+2\delta g_iy_i+\delta^2g_i\equiv E_y+2^{K-1}\eta\,g_iy_i\pmod{2^K}.
\]
Since $g_ix_i$ is odd, choosing $\eta$ we get $E_{xy}\equiv0\pmod{2^K}$; $E_y$ is still $\equiv0\pmod{2^{K-1}}$, and $E_x$ does not change.

\emph{Step 3: $E_y$.} Replace $y$ by $\mu y$, with $\mu=1+2^{t-1}w$ and $w\in\{0,1\}$; $\mu^2=1+2^tw+2^{2t-2}w^2$. Since $Q_0(y)=d_0+E_y$, $\nu_2(d_0)=d$ and $E_y\equiv0\pmod{2^{d+t}}$,
\[
E_y\mapsto \mu^2Q_0(y)-d_0=E_y+(2^tw+2^{2t-2}w^2)(d_0+E_y)\equiv E_y+2^{d+t}wv_0\pmod{2^{d+t+1}},
\]
because $2^{2t-2}d_0$ has valuation $\ge d+2t-2\ge d+t+1$ (as $t\ge3$) and the terms with $E_y$ have valuation $\ge d+2t$. Since $v_0$ is odd and $2^{d+t+1}=2^K$, choosing $w$ we get $E_y\equiv0\pmod{2^K}$. $E_{xy}\mapsto\mu E_{xy}\equiv0$, and $E_x$ does not change.

The corrections are multiples of $2^{K-2}$ or of $2^{t-1}$, and $K-2\ge t-1\ge2$. Hence $x'\equiv x$, $y'\equiv y\pmod{2^{t-1}}$, they do not change modulo 2, and $Q^*(x'\times y')\equiv Q^*(x\times y)$ is still odd.
\end{proof}

\begin{lemma}[Lifting of classes]\label{lem:lev}
Let $k\ge3$ and let $C$ be a class of level $k$ in $F_k(s,r)$ with $t=k-r\ge3$. Above $C$ there is exactly one class of level $k+1$, contained in $F_{k+1}(s,r)$. In particular, $\NN_{k+1}(s,r)=\NN_k(s,r)$.
\end{lemma}
\begin{proof}
Every pair lifts, and the valuations $s\le r\le k-3$ do not change. Let $(a',b')$, $(c',d')$ be lifts of $(a,b),(c,d)\in C$. Since $Q_{a',b'}\equiv Q_{a,b}$ and $c'\equiv c$, $d'\equiv d$ modulo $2^k$, the isomorphism at level $k$ gives, by Lemma~\ref{lem:red}, $x,y$ as in Lemma~\ref{lem:levsol}, and the latter gives an isomorphism $H(c',d')\cong H(a',b')$.
\end{proof}

\begin{corollary}[Passage to $\Z_2$ and Hilbert symbol]\label{cor:hilbert}
Let $H(a,b)$ and $H(c,d)$ be rings in the same family $F_k(s,r)$, with $s\le r\le k-3$. If they are isomorphic over $\Z_{2^k}$, then for any lifts $a,b,c,d\in\Z_2$ the quaternion algebras $(a,b)_{\Q_2}$ and $(c,d)_{\Q_2}$ are isomorphic. In particular, the Hilbert symbols coincide: $(a,b)_2=(c,d)_2$.
\end{corollary}
\begin{proof}
Starting from a solution $x_k,y_k$ of Lemma~\ref{lem:red} modulo $2^k$ (for the reductions of the fixed lifts), Lemma~\ref{lem:levsol} gives solutions $x_m,y_m$ modulo $2^m$ for every $m\ge k$, with $x_{m+1}\equiv x_m$ and $y_{m+1}\equiv y_m\pmod{2^{m-r-1}}$. These are Cauchy sequences in $\Z_2^3$, and their limits $x,y$ satisfy $Q(x)=c$, $Q(y)=d$, $B(x,y)=0$ (since $2B=0$ in $\Z_2$) and $Q^*(x\times y)\in\Z_2^\times$. Then $i\mapsto x$, $j\mapsto y$ defines an isomorphism between the $\Z_2$-algebras $H_{\Z_2}(c,d)$ and $H_{\Z_2}(a,b)$ (free with basis $1,i,j,ij$), and tensoring with $\Q_2$ one between $(c,d)_{\Q_2}$ and $(a,b)_{\Q_2}$. Since $(a,b)_2=1$ exactly when $(a,b)_{\Q_2}$ splits, the symbols coincide.
\end{proof}

\section{Classification of the families}\label{sec:bloques}

\paragraph{Conventions.} All expressions for $I_1$ and $I_2$ are understood to be reduced to their moduli of definition, $2^{\min(3,k-s)}$ and $2^{\min(3,t)}$, identifying elements that coincide. Thus, for example, $I_1=\{u,u+4\}$ is a single element if the modulus is 4. We use the classical symbols $\varepsilon(w)=\frac{w-1}{2}\bmod2$ and $\omega(w)=\frac{w^2-1}{8}\bmod2$ for odd $w$, and the formula $(2^su,2^rv)_2=(-1)^{\varepsilon(u)\varepsilon(v)+s\,\omega(v)+r\,\omega(u)}$ \cite{S}. Recall that $\omega(uv)=\omega(u)+\omega(v)$.

\begin{lemma}[Invariants]\label{lem:inv}
Let $H(a,b)\in F_k(s,r)$ and let $Q$ be its form. The following are isomorphism invariants:
\begin{enumerate}[label=(\alph*)]
\item $I_1$: the classes modulo $2^{\min(3,k-s)}$ of $Q(x)/2^s$ when $\nu_2(Q(x))=s$. It is the set of odd values of $ux^2+2^dvy^2-2^ruvz^2$ with $x^2,y^2,z^2\in\{0,1,4\}$.
\item If $t\ge1$, $I_2$: the classes modulo $2^{\min(3,t)}$ of $Q(x)/2^r$ when $x\in L$ and $\nu_2(Q(x))=r$, where $L=\{x:2B(x,y)\equiv0\pmod{2^{r+1}}\ \forall y\}=\{x_1\equiv0\pmod{2^d}\}$. It is the set of odd values of $2^dux^2+vy^2-2^suvz^2$.
\item If $t\ge3$, the Hilbert symbol $H=(2^su,2^rv)_2$.
\item If $s\ge3$, $d\in\{0,2\}$ and $t=3$, $I_+$: the values of $Q_0=Q/2^s$, modulo $2^{d+3}$, of valuation $\ge d+1$ on vectors primitive modulo the radical of $Q_0$. It is $I_+=\{2^d(u+v)\}$.
\end{enumerate}
\end{lemma}
\begin{proof}
The invariants are used to compare rings within the same family, which is all that is needed: by Proposition~\ref{prop:familias}, different families do not share classes, except $F_k(k-1,k-1)$ and $F_k(k-1,k)$, which have one class each and require no invariants. In particular, $s$ and $r$ are fixed. An isometry preserves the values of $Q$ and preserves $L$, which is defined in terms of the polar form $2B$; hence (a) and (b) are invariants. As for the formulas: if $\nu_2(Q(x))=s$, the value $Q(x)/2^s$ is odd, and modulo 8 only the $x_i^2\bmod8\in\{0,1,4\}$ matter; moreover $2B(x,e_1)=2^{s+1}ux_1$, and on $L$, with $x_1=2^dx'$, we have $Q=2^r(2^dux'^2+vx_2^2-2^suvx_3^2)$. (c) is Corollary~\ref{cor:hilbert}. (d) An isometry of $Q$ modulo $2^k$ is an isometry of $Q_0$ modulo $2^{k-s}=2^{d+3}$, and $Q_0=\langle u,2^dv,0\rangle$ because $s\ge3=t$. By Lemma~\ref{lem:radical}(c), $\overline{\Rad(Q_0)}=\langle e_3\rangle$, so the vectors primitive modulo the radical are those with $x_1$ or $x_2$ odd. If $d=0$, the value has valuation $\ge1$ exactly when $x_1,x_2$ are both odd, and it equals $u+v\pmod8$. If $d=2$, odd $x_1$ gives valuation 0; $x_1=2y$ with $x_2$ odd gives $4(uy^2+v)\pmod{32}$, of valuation 2 if $y$ is even and equal to $4(u+v)$ if $y$ is odd.
\end{proof}

\paragraph{Reduction.} By Lemma~\ref{lem:lev}, if $t\ge4$ and $k-1\ge4$ then $\NN_k(s,r)=\NN_{k-1}(s,r)$. Going down in level, it suffices to treat the cases with $t\le3$, together with the exceptional case $s=r=0$, in which $t=k\ge4$. The latter is treated directly in Proposition~\ref{prop:A-d0}, whose argument for $s=0$ only uses the moves and the Hilbert symbol, which are valid for every $t\ge3$. In the tables, the column $t=3$ corresponds to $\bar t=3$.

In each proposition, the \emph{upper bound} is certified in Table~\ref{tab:cert} of the Appendix: for each class a representative is given and, for each pair, the word of moves (Lemma~\ref{lem:mov}) that takes it to the representative. The \emph{lower bound} is obtained with the invariants of Lemma~\ref{lem:inv}, whose values on the representatives are in the same table and are pairwise distinct. The text also explains why these descriptions arise.

\begin{proposition}[$d\ge3$]\label{prop:A-d3}
If $r-s\ge3$, the classes of $F_k(s,r)$ are determined by $u\bmod 8$ and by:
\begin{center}\upshape
\begin{tabular}{llcccc}
\toprule
& Additional datum & $t=0$ & $t=1$ & $t=2$ & $t=3$\\
\midrule
$s\ge3$ & $v\bmod 2^t$ & 4 & 4 & 8 & 16\\
$s=2$ & $v\bmod 2^{\min(t,2)}$ & 4 & 4 & 8 & 8\\
$s=1$ & if $t=3$: the set $\{v,\ v(1-2u)\}\bmod 8$ & 4 & 4 & 4 & 8\\
$s=0$ & if $t\ge2$ and $u\equiv3\ (4)$: $v\bmod4$ & 4 & 4 & 6 & 6\\
\bottomrule
\end{tabular}
\end{center}
\end{proposition}
\begin{proof}
\emph{Upper bound.} Since $d,r\ge3$, B and C are trivial and $u\bmod 8$ does not change. If $s\ge3$, A does not act either. If $s=2$, A gives $v\mapsto v+4$. If $s=1$, A gives $v\mapsto v(1-2u)\equiv v+2\pmod 4$, which for $t\le2$ reaches every $v$. If $s=0$, A gives $v\mapsto v+4$ and D gives $v\mapsto-uv$: if $u\equiv1\pmod4$, then $-uv\equiv-v\pmod4$ and every $v$ is reached; if $u\equiv3\pmod4$, then $-uv\equiv v\pmod4$.

\emph{Lower bound.} Since $d,r\ge3$, $I_1=\{u\}$. For $t\ge1$, the term $2^dux^2$ of $I_2$ is $\equiv0\pmod 8$, and $I_2$ is $\{v\}$ if $s\ge3$; $\{v,v+4\}$ if $s=2$; $\{v,v(1-2u)\}$ if $s=1$; and $\{v,v+4,-uv,-uv+4\}$ if $s=0$, which modulo 4 is $\{v,-uv\}$. In each row, $(I_1,I_2)$ determines exactly the indicated datum.
\end{proof}

\begin{proposition}[$d=2$]\label{prop:A-d2}
If $r-s=2$, the classes of $F_k(s,r)$ are determined by $u\bmod4$ and by:
\begin{center}\upshape
\begin{tabular}{llcccc}
\toprule
& Additional datum & $t=0$ & $t=1$ & $t=2$ & $t=3$\\
\midrule
$s\ge3$ & $v\bmod4$ if $t\ge2$; $u+v\bmod8$ if $t=3$ & 2 & 2 & 4 & 8\\
$s=2$ & $v\bmod4$ if $t\ge2$ & 2 & 2 & 4 & 4\\
$s=1$ & if $t=3$: $\varepsilon(u)\varepsilon(v)+\omega(uv)$ & -- & 2 & 2 & 4\\
$s=0$ & if $u\equiv3\ (4)$: $v\bmod4$ & -- & -- & 3 & 3\\
\bottomrule
\end{tabular}
\end{center}
\end{proposition}
\begin{proof}
\emph{Upper bound.} C gives $(u,v)\mapsto(u+4,v+4)$, which preserves $u\bmod4$, $v\bmod4$ and $u+v\bmod8$; if $s\ge3$ it is the only move. If $s=2$, A also gives $v\mapsto v+4$. If $s=1$, A gives $v\mapsto v(1-2u)$, which changes $v\bmod4$, and together with C the orbits have 4 elements. If $s=0$, A and B give $v\mapsto v+4$ and $u\mapsto u+4$, and D gives $v\mapsto-uv$, as in Proposition~\ref{prop:A-d3}.

\emph{Lower bound.} $I_1=\{u,u+4\}$ gives $u\bmod4$. If $t\ge2$, $I_2$ modulo 4 is $\{v\}$ if $s\ge2$, and $\{v,-uv\}$ if $s=0$. If $s=1$ and $t=3$, $H=(2u,8v)_2$ gives $\varepsilon(u)\varepsilon(v)+\omega(u)+\omega(v)$. If $s\ge3$ and $t=3$, $I_+=\{4(u+v)\}$ gives $u+v\bmod8$.
\end{proof}

\begin{proposition}[$d=1$]\label{prop:A-d1}
If $r-s=1$, the classes of $F_k(s,r)$ are (sets taken modulo 8):
\begin{center}\upshape
\begin{tabular}{llcccc}
\toprule
& Classes determined by & $t=0$ & $t=1$ & $t=2$ & $t=3$\\
\midrule
$s\ge3$ & $\{u,u+2v\}$ if $t\ge2$; also $\{v,v+2u\}$ if $t=3$ & 1 & 1 & 4 & 8\\
$s=2$ & $\{u,u+2v\}$ if $t\ge2$ & -- & 1 & 4 & 4\\
$s=1$ & if $t=3$: $\varepsilon(u)\varepsilon(v)+\omega(v)$ & -- & -- & 1 & 2\\
$s=0$ & $\varepsilon(u)\varepsilon(v)+\omega(u)$ & -- & -- & -- & 2\\
\bottomrule
\end{tabular}
\end{center}
\end{proposition}
\begin{proof}
\emph{Upper bound.} C gives $(u,v)\mapsto(u+2v,v+2u)$, which preserves $\{u,u+2v\}$ and $\{v,v+2u\}$. If $s\ge3$ it is the only move; for $t\le1$, $u$ only matters modulo 4 and C changes it, so there is a single class. If $s=2$, A gives $v\mapsto v+4$, which preserves $\{u,u+2v\}$. If $s=1$, A and B give $v\mapsto v(1-2u)$ and $u\mapsto u+4$. If $s=0$, A, B and D give $v\mapsto v+4$, $u\mapsto u(1-2v)$ and $v\mapsto-uv$.

\emph{Lower bound.} If $s\ge2$ and $t\ge2$, $I_1=\{u,u+2v\}$; if $s\ge3$ and $t=3$, $I_2=\{v,v+2u\}$. If $s\le1$ and $t=3$, $H=(2^su,2^{s+1}v)_2$ equals $\varepsilon(u)\varepsilon(v)+\omega(v)$ for $s=1$ and $\varepsilon(u)\varepsilon(v)+\omega(u)$ for $s=0$.
\end{proof}

\begin{proposition}[$s=r$]\label{prop:A-d0}
If $s=r$ (unordered pairs), the classes of $F_k(s,s)$ are:
\begin{center}\upshape
\begin{tabular}{llcccc}
\toprule
& Classes determined by & $t=0$ & $t=1$ & $t=2$ & $t=3$\\
\midrule
$s\ge3$ & $\{u,v\}\bmod4$ if $t\ge2$; also $u+v\bmod 8$ if $t=3$ & 1 & 1 & 3 & 6\\
$s=2$ & $\{u,v\}\bmod4$ & -- & -- & 3 & 3\\
$s=1$ & $\varepsilon(u)\varepsilon(v)+\omega(uv)$ & -- & -- & -- & 2\\
$s=0$ & $\varepsilon(u)\varepsilon(v)$, i.e., whether $u\equiv v\equiv3\ (4)$ or not & -- & -- & -- & 2\\
\bottomrule
\end{tabular}
\end{center}
\end{proposition}
\begin{proof}
\emph{Upper bound.} S exchanges $u$ and $v$, and C gives $(u+4,v+4)$; if $s\ge3$ there is nothing else. If $s=2$, A and B give $v\mapsto v+4$ and $u\mapsto u+4$. If $s=1$, A and B give $v\mapsto v(1-2u)$ and $u\mapsto u(1-2v)$; if $s=0$, also D.

\emph{Lower bound.} If $s\ge2$, $I_1$ is the set of odd values of $ux^2+vy^2-2^suvz^2$, which is $\{u,u+4,v,v+4\}$, and gives $\{u,v\}\bmod 4$. If $s\ge3$ and $t=3$, $I_+=\{u+v\}$ modulo 8. If $s\le1$, $H=(2^su,2^sv)_2$ equals $\varepsilon(u)\varepsilon(v)+s\,\omega(uv)$.

The case $s=r=0$ with $t=k\ge4$ is included: the moves A, B, C, D, S do not depend on $t$ when $t\ge3$ (the precision of $u$ and $v$ is 8), and Corollary~\ref{cor:hilbert} applies because $t\ge3$.
\end{proof}

\begin{theorem}\label{teo:R}
For every $k\ge4$ and every family, $\NN_k(s,r)=R(\bar s,\bar d,\bar t)$.
\end{theorem}
\begin{proof}
By the reduction, it suffices to treat $t\le3$ and the case $s=r=0$. Propositions~\ref{prop:A-d3}--\ref{prop:A-d0} cover all the values of $(\bar s,\bar d,t)$ that occur with $k\ge4$, and their numbers of classes are those of Table~\ref{tab:regla}.
\end{proof}

\section{The main theorem}

\begin{proposition}\label{prop:A-48}
$\NN(4)=7$ and $\NN(8)=16$; the classes are listed in Table~\ref{tab:small} of the Appendix.
\end{proposition}
\begin{proof}
\emph{Upper bound.} Within each class, the isomorphisms are obtained with the moves of Lemma~\ref{lem:bin} applied directly to $(a,b)$, with squares of units, with S, with D ($a$ odd: $(a,b)\mapsto(a,-ab)$) and with the move E: if $2a=0$, $(a,b)\mapsto(a,a+b)$ via $j\mapsto i+j$, as in Lemma~\ref{lem:solap}. \emph{Lower bound.} The set of values of $Q$ on vectors primitive modulo the radical and $\rho(Q)$ are invariants (Lemma~\ref{lem:radical}); since the squares modulo 8 are $0,1,4$, they can be computed by hand, and Table~\ref{tab:small} shows that they take different values on different classes.
\end{proof}

\begin{theorem}\label{teo:C}
$\NN(2^k)=32,56,90$ for $k=4,5,6$, and for $k\ge7$
\[
\NN(2^{k+1})=\NN(2^k)+16k-52,\qquad \NN(2^7)=138,\qquad \NN(2^k)=8k^2-60k+166 .
\]
\end{theorem}
\begin{proof}
For $k\ge4$, by Proposition~\ref{prop:familias} and Theorem~\ref{teo:R}, $\NN(2^k)=\sum_{s\le r}R(\bar s,\bar d,\bar t)-1$; summing Table~\ref{tab:regla} gives 32, 56, 90 and 138 for $k=4,5,6,7$.

\emph{Inductive step.} By Lemma~\ref{lem:lev}, the families with $t\ge4$ at level $k+1$ have the same classes as those with $t\ge3$ at level $k$. Grouping the remaining ones by the value of $r$ (the row $r=k+1-t'$ at level $k+1$ against the same $r$ at level $k$, where $t=t'-1$),
\[
\NN(2^{k+1})-\NN(2^k)=\sum_{t'=0}^{3}\ \sum_{s=0}^{k+1-t'}\Delta_{t'}(s),\qquad \Delta_{t'}(s)=R(\cdot,\cdot,t')-R(\cdot,\cdot,t'-1),
\]
with $R(\cdot,\cdot,-1)=0$; the overlap of Proposition~\ref{prop:familias} lies between families with $t\le1$ at both levels and cancels out. For $3\le s\le r-3$ (generic case), Table~\ref{tab:regla} gives $\Delta_0,\Delta_1,\Delta_2,\Delta_3=4,0,4,8$: the new family $b=0$ (4 classes), the family $b=2^k$, which inherits those of the old $b\equiv0$, and the gain of one bit of $v$ when $b=2^{k-1}v$ ($4\to8$) and when $b=2^{k-2}v$ ($8\to16$). The rows have $k+2$, $k+1$, $k$ and $k-1$ terms, so the generic total is $4(k+2)+4k+8(k-1)=16k$. At the boundaries, Table~\ref{tab:regla} gives the deficits with respect to the generic case:
\begin{center}
\begin{tabular}{lcccc}
\toprule
& $t'=0$ & $t'=1$ & $t'=2$ & $t'=3$\\
\midrule
$s=0,1,2$ & $0,0,0$ & $0,0,0$ & $2,4,0$ & $8,4,8$\\
$r-s=2,1,0$ & $2,3,3$ & $0,0,0$ & $2,1,2$ & $4,4,5$\\
\bottomrule
\end{tabular}
\end{center}
Each row of deficits adds up to 26, and for $k\ge7$ the two boundaries do not overlap (the shortest row has $r=k-2\ge5$). Hence $\NN(2^{k+1})-\NN(2^k)=16k-52$, and summing from $\NN(2^7)=138$ we obtain $\NN(2^k)=8k^2-60k+166$.
\end{proof}

\begin{proof}[Proof of Theorem~\ref{teo:principal}]
By Lemma~\ref{lem:mult} and \cite{GMO18}, it suffices to compute $\NN(2^k)$. $\NN(2)=1$ by Remark~\ref{obs:k1}, $\NN(4)=7$ and $\NN(8)=16$ by Proposition~\ref{prop:A-48}, and the rest is Theorem~\ref{teo:C}.
\end{proof}

\section{Additional computer verification}\label{sec:ordenador}

The proof can be verified without running any program. The computations provide an additional check along partially independent routes. Two remarks are in order: the certificates in the Appendix were \emph{generated} by a program, but they are \emph{checked} by hand; and some of the checks below use mutually different algorithms, although all of them share the structural results of the paper. The supplementary material (version 1.4; SHA-256 checksums of the files in \texttt{anc/SHA256SUMS.txt}; available as ancillary files of the arXiv version of this article, directory \texttt{anc/}) contains programs in Python~3.13 with NumPy~2.5, with a file \texttt{README.txt} describing them. The script \texttt{run\_all.sh} runs all of them; each one ends with an assertion that stops it if anything fails, and the complete output is included.
\begin{enumerate}
\item \emph{Exact classification} (\texttt{reduced3.py}, $k=4,\dots,7$). Rings are represented by pairs $(a,b)\in\Z_{2^k}^2$. They are reduced modulo $(a,b)\sim(at^2,bw^2)\sim(b,a)$, which are isomorphisms (Lemma~\ref{lem:unidades}). They are grouped by the representation numbers $\#\{x\in R^3:Q(x)=m\}$, which are isometry invariants. Within each group, a witness $(x,y)$ of Lemma~\ref{lem:red} is searched for. The search is restricted to $x$ with coordinates in $[0,2^{k-1}]$. It is exhaustive because, if $(x,y)$ is a witness, changing simultaneously in $x$ and in $y$ the sign of the same coordinate gives another witness: $Q(x)$, $Q(y)$ and $2B(x,y)$ are preserved, and $x\times y$ changes as $\pm\sigma(x\times y)$ for a sign matrix $\sigma$, so that $Q^*(x\times y)$ does not change. If the exhaustive search fails, the rings are not isomorphic. Result: 32, 56, 90 and 138 classes, and the program certifies that each group is a single class.
\item \emph{Witnesses} (\texttt{verify\_witnesses.py}). The 408 witness isomorphisms of the previous classification are checked against the definition of a ring isomorphism: the linear map $1\mapsto1$, $i\mapsto X$, $j\mapsto Y$, $ij\mapsto XY$ respects the 16 products of the basis and is bijective. This check does not use Lemma~\ref{lem:red}.
\item \emph{Table of values} (\texttt{famtable.py}, \texttt{build\_rule.py}). The counts per family of the exact classification, which uses neither the moves of Lemma~\ref{lem:mov} nor the invariants of Section~\ref{sec:bloques}, agree with Table~\ref{tab:regla} in the 100 families with $k=4,\dots,7$.
\item \emph{Orbits} (\texttt{localmodel.py}, \texttt{certificates.py}). The orbits of the moves are computed with two different implementations: the direct application of Lemma~\ref{lem:bin} to the triples of coefficients, and the formulas of Lemma~\ref{lem:mov} on pairs. Both give the same values of $R$ for the 47 types. The second one produces the certificates of Table~\ref{tab:cert}; the 407 pairs are checked with their words, taking the empty word for each representative.
\item \emph{Invariants} (\texttt{intrinsic.py}, \texttt{checkdesc.py}, \texttt{audit\_invariants.py}). It is checked that $I_1,I_2,H,I_+$ are constant on the orbits and separate them, and that the descriptions in Propositions~\ref{prop:A-d3}--\ref{prop:A-d0} agree with the orbits. Moreover, the invariants of the 407 pairs are recomputed directly from their definitions, by enumerating vectors and without using the formulas of Lemma~\ref{lem:inv}; they agree with the values printed in Table~\ref{tab:cert}, and points 3 and 4 of its protocol hold.
\item \emph{Formula} (\texttt{formula.py}): base case, recurrence for $k=7,\dots,15$ and closed formula.
\end{enumerate}
Check 3 is the most significant one: it compares a classification that only uses the criterion of Lemma~\ref{lem:red} with a table obtained from the moves, two routes that only share the structural results of Sections~3 and~5.

\section*{Statements and Declarations}

\paragraph{Funding.} The authors did not receive support from any organization for the submitted work.

\paragraph{Competing interests.} The authors have no relevant financial or non-financial interests to disclose.

\paragraph{Data and code availability.} The programs and their complete output used in Section~\ref{sec:ordenador} are available as ancillary files of the arXiv version of this article (directory \texttt{anc/}).

\paragraph{Author contributions.} All authors contributed equally to the conception, proofs and writing of this work, and read and approved the final manuscript.

\paragraph{Use of AI tools.} An AI assistant (Claude, Anthropic) was used during this work to explore proof strategies, write and run the verification programs, and draft and translate the manuscript. The authors checked all mathematical arguments and computations and take full responsibility for the content.

\appendix
\renewcommand{\thetable}{A\arabic{table}}\renewcommand{\theHtable}{A\arabic{table}}
\setcounter{table}{0}
\section*{Appendix: certificates}
\addcontentsline{toc}{section}{Appendix}

\paragraph{Orbits.} Table~\ref{tab:cert} gives, for each type, one row per class. Each pair $(u,v)$ is written with two digits, $u$ modulo $2^{\min(3,d+t)}$ and $v$ modulo $2^{\min(3,t)}$; an asterisk indicates that $v$ does not matter ($b=0$). The first pair in each row is the representative; the others carry the word of moves of Lemma~\ref{lem:mov} which, applied from left to right, transforms them into the representative. In the diagonal families ordered pairs are listed (S relates them). The last column gives the invariants of Lemma~\ref{lem:inv} used in the corresponding proposition, evaluated at the representative; within each type they are pairwise distinct. For the table to be a complete certificate, the reader checks in each type:
\begin{enumerate}
\item that each admissible pair appears exactly once (there are 407 pairs in total);
\item that each word takes its pair to the representative of its row (applying the formulas of Lemma~\ref{lem:mov});
\item that the indicated invariants are constant along the row (with the formulas of Lemma~\ref{lem:inv});
\item that these invariants are different in different rows.
\end{enumerate}
Points 1 and 2 give the upper bound, and points 3 and 4 the lower bound; the number of rows is $R$.

{\small
\begin{longtable}{p{9.6cm}p{5.2cm}}
\caption{Certificates: classes, words of moves and invariants.}\label{tab:cert}\\
\toprule
Pairs (representative first) and words & Invariants of the representative\\
\midrule\endfirsthead
\toprule Pairs and words & Invariants\\\midrule\endhead
\multicolumn{2}{l}{\textbf{Type $(0,1,3)$}: 2 classes; moves A, B, C, D; moduli 8/8}\\
\parbox[t]{9.6cm}{\raggedright 11, 13\,DA, 15\,A, 17\,D, 33\,C, 37\,CA, 71\,B, 75\,BA} & \parbox[t]{5.2cm}{\raggedright $H=+1$}\\[1pt]
\parbox[t]{9.6cm}{\raggedright 31, 35\,A, 51\,B, 53\,CA, 55\,BA, 57\,C, 73\,CB, 77\,BC} & \parbox[t]{5.2cm}{\raggedright $H=-1$}\\[1pt]
\midrule
\multicolumn{2}{l}{\textbf{Type $(1,1,2)$}: 1 class; moves A, B, C; moduli 8/4}\\
\parbox[t]{9.6cm}{\raggedright 11, 13\,A, 31\,AC, 33\,C, 51\,B, 53\,BA, 71\,CA, 73\,CB} & \parbox[t]{5.2cm}{\raggedright --}\\[1pt]
\midrule
\multicolumn{2}{l}{\textbf{Type $(1,1,3)$}: 2 classes; moves A, B, C; moduli 8/8}\\
\parbox[t]{9.6cm}{\raggedright 11, 17\,A, 31\,AC, 33\,C, 51\,B, 57\,BA, 71\,CA, 73\,CB} & \parbox[t]{5.2cm}{\raggedright $H=+1$}\\[1pt]
\parbox[t]{9.6cm}{\raggedright 13, 15\,A, 35\,CB, 37\,CA, 53\,B, 55\,BA, 75\,C, 77\,AC} & \parbox[t]{5.2cm}{\raggedright $H=-1$}\\[1pt]
\midrule
\multicolumn{2}{l}{\textbf{Type $(2,1,1)$}: 1 class; moves A, C; moduli 4/2}\\
\parbox[t]{9.6cm}{\raggedright 11, 31\,C} & \parbox[t]{5.2cm}{\raggedright --}\\[1pt]
\midrule
\multicolumn{2}{l}{\textbf{Type $(2,1,2)$}: 4 classes; moves A, C; moduli 8/4}\\
\parbox[t]{9.6cm}{\raggedright 11, 33\,C} & \parbox[t]{5.2cm}{\raggedright $I_1=\{1,3\}$}\\[1pt]
\parbox[t]{9.6cm}{\raggedright 13, 71\,C} & \parbox[t]{5.2cm}{\raggedright $I_1=\{1,7\}$}\\[1pt]
\parbox[t]{9.6cm}{\raggedright 31, 53\,C} & \parbox[t]{5.2cm}{\raggedright $I_1=\{3,5\}$}\\[1pt]
\parbox[t]{9.6cm}{\raggedright 51, 73\,C} & \parbox[t]{5.2cm}{\raggedright $I_1=\{5,7\}$}\\[1pt]
\midrule
\multicolumn{2}{l}{\textbf{Type $(2,1,3)$}: 4 classes; moves A, C; moduli 8/8}\\
\parbox[t]{9.6cm}{\raggedright 11, 15\,A, 33\,C, 37\,CA} & \parbox[t]{5.2cm}{\raggedright $I_1=\{1,3\}$}\\[1pt]
\parbox[t]{9.6cm}{\raggedright 13, 17\,A, 71\,CA, 75\,C} & \parbox[t]{5.2cm}{\raggedright $I_1=\{1,7\}$}\\[1pt]
\parbox[t]{9.6cm}{\raggedright 31, 35\,A, 53\,CA, 57\,C} & \parbox[t]{5.2cm}{\raggedright $I_1=\{3,5\}$}\\[1pt]
\parbox[t]{9.6cm}{\raggedright 51, 55\,A, 73\,C, 77\,CA} & \parbox[t]{5.2cm}{\raggedright $I_1=\{5,7\}$}\\[1pt]
\midrule
\multicolumn{2}{l}{\textbf{Type $(3,1,0)$}: 1 class; moves C; moduli 2/--}\\
\parbox[t]{9.6cm}{\raggedright 1*} & \parbox[t]{5.2cm}{\raggedright --}\\[1pt]
\midrule
\multicolumn{2}{l}{\textbf{Type $(3,1,1)$}: 1 class; moves C; moduli 4/2}\\
\parbox[t]{9.6cm}{\raggedright 11, 31\,C} & \parbox[t]{5.2cm}{\raggedright --}\\[1pt]
\midrule
\multicolumn{2}{l}{\textbf{Type $(3,1,2)$}: 4 classes; moves C; moduli 8/4}\\
\parbox[t]{9.6cm}{\raggedright 11, 33\,C} & \parbox[t]{5.2cm}{\raggedright $I_1=\{1,3\}$}\\[1pt]
\parbox[t]{9.6cm}{\raggedright 13, 71\,C} & \parbox[t]{5.2cm}{\raggedright $I_1=\{1,7\}$}\\[1pt]
\parbox[t]{9.6cm}{\raggedright 31, 53\,C} & \parbox[t]{5.2cm}{\raggedright $I_1=\{3,5\}$}\\[1pt]
\parbox[t]{9.6cm}{\raggedright 51, 73\,C} & \parbox[t]{5.2cm}{\raggedright $I_1=\{5,7\}$}\\[1pt]
\midrule
\multicolumn{2}{l}{\textbf{Type $(3,1,3)$}: 8 classes; moves C; moduli 8/8}\\
\parbox[t]{9.6cm}{\raggedright 11, 33\,C} & \parbox[t]{5.2cm}{\raggedright $I_1=\{1,3\}$; $I_2=\{1,3\}$}\\[1pt]
\parbox[t]{9.6cm}{\raggedright 13, 75\,C} & \parbox[t]{5.2cm}{\raggedright $I_1=\{1,7\}$; $I_2=\{3,5\}$}\\[1pt]
\parbox[t]{9.6cm}{\raggedright 15, 37\,C} & \parbox[t]{5.2cm}{\raggedright $I_1=\{1,3\}$; $I_2=\{5,7\}$}\\[1pt]
\parbox[t]{9.6cm}{\raggedright 17, 71\,C} & \parbox[t]{5.2cm}{\raggedright $I_1=\{1,7\}$; $I_2=\{1,7\}$}\\[1pt]
\parbox[t]{9.6cm}{\raggedright 31, 57\,C} & \parbox[t]{5.2cm}{\raggedright $I_1=\{3,5\}$; $I_2=\{1,7\}$}\\[1pt]
\parbox[t]{9.6cm}{\raggedright 35, 53\,C} & \parbox[t]{5.2cm}{\raggedright $I_1=\{3,5\}$; $I_2=\{3,5\}$}\\[1pt]
\parbox[t]{9.6cm}{\raggedright 51, 73\,C} & \parbox[t]{5.2cm}{\raggedright $I_1=\{5,7\}$; $I_2=\{1,3\}$}\\[1pt]
\parbox[t]{9.6cm}{\raggedright 55, 77\,C} & \parbox[t]{5.2cm}{\raggedright $I_1=\{5,7\}$; $I_2=\{5,7\}$}\\[1pt]
\midrule
\multicolumn{2}{l}{\textbf{Type $(0,2,2)$}: 3 classes; moves A, B, C, D; moduli 8/4}\\
\parbox[t]{9.6cm}{\raggedright 11, 13\,D, 51\,B, 53\,DB} & \parbox[t]{5.2cm}{\raggedright $I_1=\{1,5\}$; $I_2=\{1,3\}$}\\[1pt]
\parbox[t]{9.6cm}{\raggedright 31, 71\,B} & \parbox[t]{5.2cm}{\raggedright $I_1=\{3,7\}$; $I_2=\{1\}$}\\[1pt]
\parbox[t]{9.6cm}{\raggedright 33, 73\,B} & \parbox[t]{5.2cm}{\raggedright $I_1=\{3,7\}$; $I_2=\{3\}$}\\[1pt]
\midrule
\multicolumn{2}{l}{\textbf{Type $(0,2,3)$}: 3 classes; moves A, B, C, D; moduli 8/8}\\
\parbox[t]{9.6cm}{\raggedright 11, 13\,DA, 15\,A, 17\,D, 51\,B, 53\,DB, 55\,C, 57\,DC} & \parbox[t]{5.2cm}{\raggedright $I_1=\{1,5\}$; $I_2=\{1,3,5,7\}$}\\[1pt]
\parbox[t]{9.6cm}{\raggedright 31, 35\,A, 71\,B, 75\,C} & \parbox[t]{5.2cm}{\raggedright $I_1=\{3,7\}$; $I_2=\{1,5\}$}\\[1pt]
\parbox[t]{9.6cm}{\raggedright 33, 37\,A, 73\,B, 77\,C} & \parbox[t]{5.2cm}{\raggedright $I_1=\{3,7\}$; $I_2=\{3,7\}$}\\[1pt]
\midrule
\multicolumn{2}{l}{\textbf{Type $(1,2,1)$}: 2 classes; moves A, C; moduli 8/2}\\
\parbox[t]{9.6cm}{\raggedright 11, 51\,C} & \parbox[t]{5.2cm}{\raggedright $I_1=\{1,5\}$}\\[1pt]
\parbox[t]{9.6cm}{\raggedright 31, 71\,C} & \parbox[t]{5.2cm}{\raggedright $I_1=\{3,7\}$}\\[1pt]
\midrule
\multicolumn{2}{l}{\textbf{Type $(1,2,2)$}: 2 classes; moves A, C; moduli 8/4}\\
\parbox[t]{9.6cm}{\raggedright 11, 13\,A, 51\,C, 53\,CA} & \parbox[t]{5.2cm}{\raggedright $I_1=\{1,5\}$}\\[1pt]
\parbox[t]{9.6cm}{\raggedright 31, 33\,A, 71\,C, 73\,CA} & \parbox[t]{5.2cm}{\raggedright $I_1=\{3,7\}$}\\[1pt]
\midrule
\multicolumn{2}{l}{\textbf{Type $(1,2,3)$}: 4 classes; moves A, C; moduli 8/8}\\
\parbox[t]{9.6cm}{\raggedright 11, 17\,A, 53\,CA, 55\,C} & \parbox[t]{5.2cm}{\raggedright $I_1=\{1,5\}$; $H=+1$}\\[1pt]
\parbox[t]{9.6cm}{\raggedright 13, 15\,A, 51\,CA, 57\,C} & \parbox[t]{5.2cm}{\raggedright $I_1=\{1,5\}$; $H=-1$}\\[1pt]
\parbox[t]{9.6cm}{\raggedright 31, 33\,A, 75\,C, 77\,CA} & \parbox[t]{5.2cm}{\raggedright $I_1=\{3,7\}$; $H=-1$}\\[1pt]
\parbox[t]{9.6cm}{\raggedright 35, 37\,A, 71\,C, 73\,CA} & \parbox[t]{5.2cm}{\raggedright $I_1=\{3,7\}$; $H=+1$}\\[1pt]
\midrule
\multicolumn{2}{l}{\textbf{Type $(2,2,0)$}: 2 classes; moves A, C; moduli 4/--}\\
\parbox[t]{9.6cm}{\raggedright 1*} & \parbox[t]{5.2cm}{\raggedright $I_1=\{1\}$}\\[1pt]
\parbox[t]{9.6cm}{\raggedright 3*} & \parbox[t]{5.2cm}{\raggedright $I_1=\{3\}$}\\[1pt]
\midrule
\multicolumn{2}{l}{\textbf{Type $(2,2,1)$}: 2 classes; moves A, C; moduli 8/2}\\
\parbox[t]{9.6cm}{\raggedright 11, 51\,C} & \parbox[t]{5.2cm}{\raggedright $I_1=\{1,5\}$}\\[1pt]
\parbox[t]{9.6cm}{\raggedright 31, 71\,C} & \parbox[t]{5.2cm}{\raggedright $I_1=\{3,7\}$}\\[1pt]
\midrule
\multicolumn{2}{l}{\textbf{Type $(2,2,2)$}: 4 classes; moves A, C; moduli 8/4}\\
\parbox[t]{9.6cm}{\raggedright 11, 51\,C} & \parbox[t]{5.2cm}{\raggedright $I_1=\{1,5\}$; $I_2=\{1\}$}\\[1pt]
\parbox[t]{9.6cm}{\raggedright 13, 53\,C} & \parbox[t]{5.2cm}{\raggedright $I_1=\{1,5\}$; $I_2=\{3\}$}\\[1pt]
\parbox[t]{9.6cm}{\raggedright 31, 71\,C} & \parbox[t]{5.2cm}{\raggedright $I_1=\{3,7\}$; $I_2=\{1\}$}\\[1pt]
\parbox[t]{9.6cm}{\raggedright 33, 73\,C} & \parbox[t]{5.2cm}{\raggedright $I_1=\{3,7\}$; $I_2=\{3\}$}\\[1pt]
\midrule
\multicolumn{2}{l}{\textbf{Type $(2,2,3)$}: 4 classes; moves A, C; moduli 8/8}\\
\parbox[t]{9.6cm}{\raggedright 11, 15\,A, 51\,CA, 55\,C} & \parbox[t]{5.2cm}{\raggedright $I_1=\{1,5\}$; $I_2=\{1,5\}$}\\[1pt]
\parbox[t]{9.6cm}{\raggedright 13, 17\,A, 53\,CA, 57\,C} & \parbox[t]{5.2cm}{\raggedright $I_1=\{1,5\}$; $I_2=\{3,7\}$}\\[1pt]
\parbox[t]{9.6cm}{\raggedright 31, 35\,A, 71\,CA, 75\,C} & \parbox[t]{5.2cm}{\raggedright $I_1=\{3,7\}$; $I_2=\{1,5\}$}\\[1pt]
\parbox[t]{9.6cm}{\raggedright 33, 37\,A, 73\,CA, 77\,C} & \parbox[t]{5.2cm}{\raggedright $I_1=\{3,7\}$; $I_2=\{3,7\}$}\\[1pt]
\midrule
\multicolumn{2}{l}{\textbf{Type $(3,2,0)$}: 2 classes; moves C; moduli 4/--}\\
\parbox[t]{9.6cm}{\raggedright 1*} & \parbox[t]{5.2cm}{\raggedright $I_1=\{1\}$}\\[1pt]
\parbox[t]{9.6cm}{\raggedright 3*} & \parbox[t]{5.2cm}{\raggedright $I_1=\{3\}$}\\[1pt]
\midrule
\multicolumn{2}{l}{\textbf{Type $(3,2,1)$}: 2 classes; moves C; moduli 8/2}\\
\parbox[t]{9.6cm}{\raggedright 11, 51\,C} & \parbox[t]{5.2cm}{\raggedright $I_1=\{1,5\}$}\\[1pt]
\parbox[t]{9.6cm}{\raggedright 31, 71\,C} & \parbox[t]{5.2cm}{\raggedright $I_1=\{3,7\}$}\\[1pt]
\midrule
\multicolumn{2}{l}{\textbf{Type $(3,2,2)$}: 4 classes; moves C; moduli 8/4}\\
\parbox[t]{9.6cm}{\raggedright 11, 51\,C} & \parbox[t]{5.2cm}{\raggedright $I_1=\{1,5\}$; $I_2=\{1\}$}\\[1pt]
\parbox[t]{9.6cm}{\raggedright 13, 53\,C} & \parbox[t]{5.2cm}{\raggedright $I_1=\{1,5\}$; $I_2=\{3\}$}\\[1pt]
\parbox[t]{9.6cm}{\raggedright 31, 71\,C} & \parbox[t]{5.2cm}{\raggedright $I_1=\{3,7\}$; $I_2=\{1\}$}\\[1pt]
\parbox[t]{9.6cm}{\raggedright 33, 73\,C} & \parbox[t]{5.2cm}{\raggedright $I_1=\{3,7\}$; $I_2=\{3\}$}\\[1pt]
\midrule
\multicolumn{2}{l}{\textbf{Type $(3,2,3)$}: 8 classes; moves C; moduli 8/8}\\
\parbox[t]{9.6cm}{\raggedright 11, 55\,C} & \parbox[t]{5.2cm}{\raggedright $I_1=\{1,5\}$; $I_2=\{1,5\}$; $I_+=\{8\}$}\\[1pt]
\parbox[t]{9.6cm}{\raggedright 13, 57\,C} & \parbox[t]{5.2cm}{\raggedright $I_1=\{1,5\}$; $I_2=\{3,7\}$; $I_+=\{16\}$}\\[1pt]
\parbox[t]{9.6cm}{\raggedright 15, 51\,C} & \parbox[t]{5.2cm}{\raggedright $I_1=\{1,5\}$; $I_2=\{1,5\}$; $I_+=\{24\}$}\\[1pt]
\parbox[t]{9.6cm}{\raggedright 17, 53\,C} & \parbox[t]{5.2cm}{\raggedright $I_1=\{1,5\}$; $I_2=\{3,7\}$; $I_+=\{0\}$}\\[1pt]
\parbox[t]{9.6cm}{\raggedright 31, 75\,C} & \parbox[t]{5.2cm}{\raggedright $I_1=\{3,7\}$; $I_2=\{1,5\}$; $I_+=\{16\}$}\\[1pt]
\parbox[t]{9.6cm}{\raggedright 33, 77\,C} & \parbox[t]{5.2cm}{\raggedright $I_1=\{3,7\}$; $I_2=\{3,7\}$; $I_+=\{24\}$}\\[1pt]
\parbox[t]{9.6cm}{\raggedright 35, 71\,C} & \parbox[t]{5.2cm}{\raggedright $I_1=\{3,7\}$; $I_2=\{1,5\}$; $I_+=\{0\}$}\\[1pt]
\parbox[t]{9.6cm}{\raggedright 37, 73\,C} & \parbox[t]{5.2cm}{\raggedright $I_1=\{3,7\}$; $I_2=\{3,7\}$; $I_+=\{8\}$}\\[1pt]
\midrule
\multicolumn{2}{l}{\textbf{Type $(0,3,0)$}: 4 classes; moves A, D; moduli 8/--}\\
\parbox[t]{9.6cm}{\raggedright 1*} & \parbox[t]{5.2cm}{\raggedright $I_1=\{1\}$}\\[1pt]
\parbox[t]{9.6cm}{\raggedright 3*} & \parbox[t]{5.2cm}{\raggedright $I_1=\{3\}$}\\[1pt]
\parbox[t]{9.6cm}{\raggedright 5*} & \parbox[t]{5.2cm}{\raggedright $I_1=\{5\}$}\\[1pt]
\parbox[t]{9.6cm}{\raggedright 7*} & \parbox[t]{5.2cm}{\raggedright $I_1=\{7\}$}\\[1pt]
\midrule
\multicolumn{2}{l}{\textbf{Type $(0,3,1)$}: 4 classes; moves A, D; moduli 8/2}\\
\parbox[t]{9.6cm}{\raggedright 11} & \parbox[t]{5.2cm}{\raggedright $I_1=\{1\}$; $I_2=\{1\}$}\\[1pt]
\parbox[t]{9.6cm}{\raggedright 31} & \parbox[t]{5.2cm}{\raggedright $I_1=\{3\}$; $I_2=\{1\}$}\\[1pt]
\parbox[t]{9.6cm}{\raggedright 51} & \parbox[t]{5.2cm}{\raggedright $I_1=\{5\}$; $I_2=\{1\}$}\\[1pt]
\parbox[t]{9.6cm}{\raggedright 71} & \parbox[t]{5.2cm}{\raggedright $I_1=\{7\}$; $I_2=\{1\}$}\\[1pt]
\midrule
\multicolumn{2}{l}{\textbf{Type $(0,3,2)$}: 6 classes; moves A, D; moduli 8/4}\\
\parbox[t]{9.6cm}{\raggedright 11, 13\,D} & \parbox[t]{5.2cm}{\raggedright $I_1=\{1\}$; $I_2=\{1,3\}$}\\[1pt]
\parbox[t]{9.6cm}{\raggedright 31} & \parbox[t]{5.2cm}{\raggedright $I_1=\{3\}$; $I_2=\{1\}$}\\[1pt]
\parbox[t]{9.6cm}{\raggedright 33} & \parbox[t]{5.2cm}{\raggedright $I_1=\{3\}$; $I_2=\{3\}$}\\[1pt]
\parbox[t]{9.6cm}{\raggedright 51, 53\,D} & \parbox[t]{5.2cm}{\raggedright $I_1=\{5\}$; $I_2=\{1,3\}$}\\[1pt]
\parbox[t]{9.6cm}{\raggedright 71} & \parbox[t]{5.2cm}{\raggedright $I_1=\{7\}$; $I_2=\{1\}$}\\[1pt]
\parbox[t]{9.6cm}{\raggedright 73} & \parbox[t]{5.2cm}{\raggedright $I_1=\{7\}$; $I_2=\{3\}$}\\[1pt]
\midrule
\multicolumn{2}{l}{\textbf{Type $(0,3,3)$}: 6 classes; moves A, D; moduli 8/8}\\
\parbox[t]{9.6cm}{\raggedright 11, 13\,DA, 15\,A, 17\,D} & \parbox[t]{5.2cm}{\raggedright $I_1=\{1\}$; $I_2=\{1,3,5,7\}$}\\[1pt]
\parbox[t]{9.6cm}{\raggedright 31, 35\,A} & \parbox[t]{5.2cm}{\raggedright $I_1=\{3\}$; $I_2=\{1,5\}$}\\[1pt]
\parbox[t]{9.6cm}{\raggedright 33, 37\,A} & \parbox[t]{5.2cm}{\raggedright $I_1=\{3\}$; $I_2=\{3,7\}$}\\[1pt]
\parbox[t]{9.6cm}{\raggedright 51, 53\,D, 55\,A, 57\,DA} & \parbox[t]{5.2cm}{\raggedright $I_1=\{5\}$; $I_2=\{1,3,5,7\}$}\\[1pt]
\parbox[t]{9.6cm}{\raggedright 71, 75\,A} & \parbox[t]{5.2cm}{\raggedright $I_1=\{7\}$; $I_2=\{1,5\}$}\\[1pt]
\parbox[t]{9.6cm}{\raggedright 73, 77\,A} & \parbox[t]{5.2cm}{\raggedright $I_1=\{7\}$; $I_2=\{3,7\}$}\\[1pt]
\midrule
\multicolumn{2}{l}{\textbf{Type $(1,3,0)$}: 4 classes; moves A; moduli 8/--}\\
\parbox[t]{9.6cm}{\raggedright 1*} & \parbox[t]{5.2cm}{\raggedright $I_1=\{1\}$}\\[1pt]
\parbox[t]{9.6cm}{\raggedright 3*} & \parbox[t]{5.2cm}{\raggedright $I_1=\{3\}$}\\[1pt]
\parbox[t]{9.6cm}{\raggedright 5*} & \parbox[t]{5.2cm}{\raggedright $I_1=\{5\}$}\\[1pt]
\parbox[t]{9.6cm}{\raggedright 7*} & \parbox[t]{5.2cm}{\raggedright $I_1=\{7\}$}\\[1pt]
\midrule
\multicolumn{2}{l}{\textbf{Type $(1,3,1)$}: 4 classes; moves A; moduli 8/2}\\
\parbox[t]{9.6cm}{\raggedright 11} & \parbox[t]{5.2cm}{\raggedright $I_1=\{1\}$; $I_2=\{1\}$}\\[1pt]
\parbox[t]{9.6cm}{\raggedright 31} & \parbox[t]{5.2cm}{\raggedright $I_1=\{3\}$; $I_2=\{1\}$}\\[1pt]
\parbox[t]{9.6cm}{\raggedright 51} & \parbox[t]{5.2cm}{\raggedright $I_1=\{5\}$; $I_2=\{1\}$}\\[1pt]
\parbox[t]{9.6cm}{\raggedright 71} & \parbox[t]{5.2cm}{\raggedright $I_1=\{7\}$; $I_2=\{1\}$}\\[1pt]
\midrule
\multicolumn{2}{l}{\textbf{Type $(1,3,2)$}: 4 classes; moves A; moduli 8/4}\\
\parbox[t]{9.6cm}{\raggedright 11, 13\,A} & \parbox[t]{5.2cm}{\raggedright $I_1=\{1\}$; $I_2=\{1,3\}$}\\[1pt]
\parbox[t]{9.6cm}{\raggedright 31, 33\,A} & \parbox[t]{5.2cm}{\raggedright $I_1=\{3\}$; $I_2=\{1,3\}$}\\[1pt]
\parbox[t]{9.6cm}{\raggedright 51, 53\,A} & \parbox[t]{5.2cm}{\raggedright $I_1=\{5\}$; $I_2=\{1,3\}$}\\[1pt]
\parbox[t]{9.6cm}{\raggedright 71, 73\,A} & \parbox[t]{5.2cm}{\raggedright $I_1=\{7\}$; $I_2=\{1,3\}$}\\[1pt]
\midrule
\multicolumn{2}{l}{\textbf{Type $(1,3,3)$}: 8 classes; moves A; moduli 8/8}\\
\parbox[t]{9.6cm}{\raggedright 11, 17\,A} & \parbox[t]{5.2cm}{\raggedright $I_1=\{1\}$; $I_2=\{1,7\}$}\\[1pt]
\parbox[t]{9.6cm}{\raggedright 13, 15\,A} & \parbox[t]{5.2cm}{\raggedright $I_1=\{1\}$; $I_2=\{3,5\}$}\\[1pt]
\parbox[t]{9.6cm}{\raggedright 31, 33\,A} & \parbox[t]{5.2cm}{\raggedright $I_1=\{3\}$; $I_2=\{1,3\}$}\\[1pt]
\parbox[t]{9.6cm}{\raggedright 35, 37\,A} & \parbox[t]{5.2cm}{\raggedright $I_1=\{3\}$; $I_2=\{5,7\}$}\\[1pt]
\parbox[t]{9.6cm}{\raggedright 51, 57\,A} & \parbox[t]{5.2cm}{\raggedright $I_1=\{5\}$; $I_2=\{1,7\}$}\\[1pt]
\parbox[t]{9.6cm}{\raggedright 53, 55\,A} & \parbox[t]{5.2cm}{\raggedright $I_1=\{5\}$; $I_2=\{3,5\}$}\\[1pt]
\parbox[t]{9.6cm}{\raggedright 71, 73\,A} & \parbox[t]{5.2cm}{\raggedright $I_1=\{7\}$; $I_2=\{1,3\}$}\\[1pt]
\parbox[t]{9.6cm}{\raggedright 75, 77\,A} & \parbox[t]{5.2cm}{\raggedright $I_1=\{7\}$; $I_2=\{5,7\}$}\\[1pt]
\midrule
\multicolumn{2}{l}{\textbf{Type $(2,3,0)$}: 4 classes; moves A; moduli 8/--}\\
\parbox[t]{9.6cm}{\raggedright 1*} & \parbox[t]{5.2cm}{\raggedright $I_1=\{1\}$}\\[1pt]
\parbox[t]{9.6cm}{\raggedright 3*} & \parbox[t]{5.2cm}{\raggedright $I_1=\{3\}$}\\[1pt]
\parbox[t]{9.6cm}{\raggedright 5*} & \parbox[t]{5.2cm}{\raggedright $I_1=\{5\}$}\\[1pt]
\parbox[t]{9.6cm}{\raggedright 7*} & \parbox[t]{5.2cm}{\raggedright $I_1=\{7\}$}\\[1pt]
\midrule
\multicolumn{2}{l}{\textbf{Type $(2,3,1)$}: 4 classes; moves A; moduli 8/2}\\
\parbox[t]{9.6cm}{\raggedright 11} & \parbox[t]{5.2cm}{\raggedright $I_1=\{1\}$; $I_2=\{1\}$}\\[1pt]
\parbox[t]{9.6cm}{\raggedright 31} & \parbox[t]{5.2cm}{\raggedright $I_1=\{3\}$; $I_2=\{1\}$}\\[1pt]
\parbox[t]{9.6cm}{\raggedright 51} & \parbox[t]{5.2cm}{\raggedright $I_1=\{5\}$; $I_2=\{1\}$}\\[1pt]
\parbox[t]{9.6cm}{\raggedright 71} & \parbox[t]{5.2cm}{\raggedright $I_1=\{7\}$; $I_2=\{1\}$}\\[1pt]
\midrule
\multicolumn{2}{l}{\textbf{Type $(2,3,2)$}: 8 classes; moves A; moduli 8/4}\\
\parbox[t]{9.6cm}{\raggedright 11} & \parbox[t]{5.2cm}{\raggedright $I_1=\{1\}$; $I_2=\{1\}$}\\[1pt]
\parbox[t]{9.6cm}{\raggedright 13} & \parbox[t]{5.2cm}{\raggedright $I_1=\{1\}$; $I_2=\{3\}$}\\[1pt]
\parbox[t]{9.6cm}{\raggedright 31} & \parbox[t]{5.2cm}{\raggedright $I_1=\{3\}$; $I_2=\{1\}$}\\[1pt]
\parbox[t]{9.6cm}{\raggedright 33} & \parbox[t]{5.2cm}{\raggedright $I_1=\{3\}$; $I_2=\{3\}$}\\[1pt]
\parbox[t]{9.6cm}{\raggedright 51} & \parbox[t]{5.2cm}{\raggedright $I_1=\{5\}$; $I_2=\{1\}$}\\[1pt]
\parbox[t]{9.6cm}{\raggedright 53} & \parbox[t]{5.2cm}{\raggedright $I_1=\{5\}$; $I_2=\{3\}$}\\[1pt]
\parbox[t]{9.6cm}{\raggedright 71} & \parbox[t]{5.2cm}{\raggedright $I_1=\{7\}$; $I_2=\{1\}$}\\[1pt]
\parbox[t]{9.6cm}{\raggedright 73} & \parbox[t]{5.2cm}{\raggedright $I_1=\{7\}$; $I_2=\{3\}$}\\[1pt]
\midrule
\multicolumn{2}{l}{\textbf{Type $(2,3,3)$}: 8 classes; moves A; moduli 8/8}\\
\parbox[t]{9.6cm}{\raggedright 11, 15\,A} & \parbox[t]{5.2cm}{\raggedright $I_1=\{1\}$; $I_2=\{1,5\}$}\\[1pt]
\parbox[t]{9.6cm}{\raggedright 13, 17\,A} & \parbox[t]{5.2cm}{\raggedright $I_1=\{1\}$; $I_2=\{3,7\}$}\\[1pt]
\parbox[t]{9.6cm}{\raggedright 31, 35\,A} & \parbox[t]{5.2cm}{\raggedright $I_1=\{3\}$; $I_2=\{1,5\}$}\\[1pt]
\parbox[t]{9.6cm}{\raggedright 33, 37\,A} & \parbox[t]{5.2cm}{\raggedright $I_1=\{3\}$; $I_2=\{3,7\}$}\\[1pt]
\parbox[t]{9.6cm}{\raggedright 51, 55\,A} & \parbox[t]{5.2cm}{\raggedright $I_1=\{5\}$; $I_2=\{1,5\}$}\\[1pt]
\parbox[t]{9.6cm}{\raggedright 53, 57\,A} & \parbox[t]{5.2cm}{\raggedright $I_1=\{5\}$; $I_2=\{3,7\}$}\\[1pt]
\parbox[t]{9.6cm}{\raggedright 71, 75\,A} & \parbox[t]{5.2cm}{\raggedright $I_1=\{7\}$; $I_2=\{1,5\}$}\\[1pt]
\parbox[t]{9.6cm}{\raggedright 73, 77\,A} & \parbox[t]{5.2cm}{\raggedright $I_1=\{7\}$; $I_2=\{3,7\}$}\\[1pt]
\midrule
\multicolumn{2}{l}{\textbf{Type $(3,3,0)$}: 4 classes; moves none; moduli 8/--}\\
\parbox[t]{9.6cm}{\raggedright 1*} & \parbox[t]{5.2cm}{\raggedright $I_1=\{1\}$}\\[1pt]
\parbox[t]{9.6cm}{\raggedright 3*} & \parbox[t]{5.2cm}{\raggedright $I_1=\{3\}$}\\[1pt]
\parbox[t]{9.6cm}{\raggedright 5*} & \parbox[t]{5.2cm}{\raggedright $I_1=\{5\}$}\\[1pt]
\parbox[t]{9.6cm}{\raggedright 7*} & \parbox[t]{5.2cm}{\raggedright $I_1=\{7\}$}\\[1pt]
\midrule
\multicolumn{2}{l}{\textbf{Type $(3,3,1)$}: 4 classes; moves none; moduli 8/2}\\
\parbox[t]{9.6cm}{\raggedright 11} & \parbox[t]{5.2cm}{\raggedright $I_1=\{1\}$; $I_2=\{1\}$}\\[1pt]
\parbox[t]{9.6cm}{\raggedright 31} & \parbox[t]{5.2cm}{\raggedright $I_1=\{3\}$; $I_2=\{1\}$}\\[1pt]
\parbox[t]{9.6cm}{\raggedright 51} & \parbox[t]{5.2cm}{\raggedright $I_1=\{5\}$; $I_2=\{1\}$}\\[1pt]
\parbox[t]{9.6cm}{\raggedright 71} & \parbox[t]{5.2cm}{\raggedright $I_1=\{7\}$; $I_2=\{1\}$}\\[1pt]
\midrule
\multicolumn{2}{l}{\textbf{Type $(3,3,2)$}: 8 classes; moves none; moduli 8/4}\\
\parbox[t]{9.6cm}{\raggedright 11} & \parbox[t]{5.2cm}{\raggedright $I_1=\{1\}$; $I_2=\{1\}$}\\[1pt]
\parbox[t]{9.6cm}{\raggedright 13} & \parbox[t]{5.2cm}{\raggedright $I_1=\{1\}$; $I_2=\{3\}$}\\[1pt]
\parbox[t]{9.6cm}{\raggedright 31} & \parbox[t]{5.2cm}{\raggedright $I_1=\{3\}$; $I_2=\{1\}$}\\[1pt]
\parbox[t]{9.6cm}{\raggedright 33} & \parbox[t]{5.2cm}{\raggedright $I_1=\{3\}$; $I_2=\{3\}$}\\[1pt]
\parbox[t]{9.6cm}{\raggedright 51} & \parbox[t]{5.2cm}{\raggedright $I_1=\{5\}$; $I_2=\{1\}$}\\[1pt]
\parbox[t]{9.6cm}{\raggedright 53} & \parbox[t]{5.2cm}{\raggedright $I_1=\{5\}$; $I_2=\{3\}$}\\[1pt]
\parbox[t]{9.6cm}{\raggedright 71} & \parbox[t]{5.2cm}{\raggedright $I_1=\{7\}$; $I_2=\{1\}$}\\[1pt]
\parbox[t]{9.6cm}{\raggedright 73} & \parbox[t]{5.2cm}{\raggedright $I_1=\{7\}$; $I_2=\{3\}$}\\[1pt]
\midrule
\multicolumn{2}{l}{\textbf{Type $(3,3,3)$}: 16 classes; moves none; moduli 8/8}\\
\parbox[t]{9.6cm}{\raggedright 11} & \parbox[t]{5.2cm}{\raggedright $I_1=\{1\}$; $I_2=\{1\}$}\\[1pt]
\parbox[t]{9.6cm}{\raggedright 13} & \parbox[t]{5.2cm}{\raggedright $I_1=\{1\}$; $I_2=\{3\}$}\\[1pt]
\parbox[t]{9.6cm}{\raggedright 15} & \parbox[t]{5.2cm}{\raggedright $I_1=\{1\}$; $I_2=\{5\}$}\\[1pt]
\parbox[t]{9.6cm}{\raggedright 17} & \parbox[t]{5.2cm}{\raggedright $I_1=\{1\}$; $I_2=\{7\}$}\\[1pt]
\parbox[t]{9.6cm}{\raggedright 31} & \parbox[t]{5.2cm}{\raggedright $I_1=\{3\}$; $I_2=\{1\}$}\\[1pt]
\parbox[t]{9.6cm}{\raggedright 33} & \parbox[t]{5.2cm}{\raggedright $I_1=\{3\}$; $I_2=\{3\}$}\\[1pt]
\parbox[t]{9.6cm}{\raggedright 35} & \parbox[t]{5.2cm}{\raggedright $I_1=\{3\}$; $I_2=\{5\}$}\\[1pt]
\parbox[t]{9.6cm}{\raggedright 37} & \parbox[t]{5.2cm}{\raggedright $I_1=\{3\}$; $I_2=\{7\}$}\\[1pt]
\parbox[t]{9.6cm}{\raggedright 51} & \parbox[t]{5.2cm}{\raggedright $I_1=\{5\}$; $I_2=\{1\}$}\\[1pt]
\parbox[t]{9.6cm}{\raggedright 53} & \parbox[t]{5.2cm}{\raggedright $I_1=\{5\}$; $I_2=\{3\}$}\\[1pt]
\parbox[t]{9.6cm}{\raggedright 55} & \parbox[t]{5.2cm}{\raggedright $I_1=\{5\}$; $I_2=\{5\}$}\\[1pt]
\parbox[t]{9.6cm}{\raggedright 57} & \parbox[t]{5.2cm}{\raggedright $I_1=\{5\}$; $I_2=\{7\}$}\\[1pt]
\parbox[t]{9.6cm}{\raggedright 71} & \parbox[t]{5.2cm}{\raggedright $I_1=\{7\}$; $I_2=\{1\}$}\\[1pt]
\parbox[t]{9.6cm}{\raggedright 73} & \parbox[t]{5.2cm}{\raggedright $I_1=\{7\}$; $I_2=\{3\}$}\\[1pt]
\parbox[t]{9.6cm}{\raggedright 75} & \parbox[t]{5.2cm}{\raggedright $I_1=\{7\}$; $I_2=\{5\}$}\\[1pt]
\parbox[t]{9.6cm}{\raggedright 77} & \parbox[t]{5.2cm}{\raggedright $I_1=\{7\}$; $I_2=\{7\}$}\\[1pt]
\midrule
\multicolumn{2}{l}{\textbf{Type $s=r$, $(\bar s,\bar t)=(0,3)$}: 2 classes; moves A, B, C, D, S; moduli 8/8}\\
\parbox[t]{9.6cm}{\raggedright 11, 13\,DA, 15\,A, 17\,D, 31\,SDA, 35\,SDB, 51\,B, 53\,DB, 55\,C, 57\,DC, 71\,SD, 75\,SDC} & \parbox[t]{5.2cm}{\raggedright $H=+1$}\\[1pt]
\parbox[t]{9.6cm}{\raggedright 33, 37\,A, 73\,B, 77\,C} & \parbox[t]{5.2cm}{\raggedright $H=-1$}\\[1pt]
\midrule
\multicolumn{2}{l}{\textbf{Type $s=r$, $(\bar s,\bar t)=(1,3)$}: 2 classes; moves A, B, C, S; moduli 8/8}\\
\parbox[t]{9.6cm}{\raggedright 11, 17\,A, 35\,CB, 37\,BA, 53\,CA, 55\,C, 71\,B, 73\,AB} & \parbox[t]{5.2cm}{\raggedright $H=+1$}\\[1pt]
\parbox[t]{9.6cm}{\raggedright 13, 15\,A, 31\,S, 33\,B, 51\,CA, 57\,C, 75\,BA, 77\,CB} & \parbox[t]{5.2cm}{\raggedright $H=-1$}\\[1pt]
\midrule
\multicolumn{2}{l}{\textbf{Type $s=r$, $(\bar s,\bar t)=(2,2)$}: 3 classes; moves A, B, C, S; moduli 4/4}\\
\parbox[t]{9.6cm}{\raggedright 11} & \parbox[t]{5.2cm}{\raggedright $I_1=\{1\}$}\\[1pt]
\parbox[t]{9.6cm}{\raggedright 13, 31\,S} & \parbox[t]{5.2cm}{\raggedright $I_1=\{1,3\}$}\\[1pt]
\parbox[t]{9.6cm}{\raggedright 33} & \parbox[t]{5.2cm}{\raggedright $I_1=\{3\}$}\\[1pt]
\midrule
\multicolumn{2}{l}{\textbf{Type $s=r$, $(\bar s,\bar t)=(2,3)$}: 3 classes; moves A, B, C, S; moduli 8/8}\\
\parbox[t]{9.6cm}{\raggedright 11, 15\,A, 51\,B, 55\,C} & \parbox[t]{5.2cm}{\raggedright $I_1=\{1,5\}$}\\[1pt]
\parbox[t]{9.6cm}{\raggedright 13, 17\,A, 31\,S, 35\,SB, 53\,B, 57\,C, 71\,SA, 75\,SC} & \parbox[t]{5.2cm}{\raggedright $I_1=\{1,3,5,7\}$}\\[1pt]
\parbox[t]{9.6cm}{\raggedright 33, 37\,A, 73\,B, 77\,C} & \parbox[t]{5.2cm}{\raggedright $I_1=\{3,7\}$}\\[1pt]
\midrule
\multicolumn{2}{l}{\textbf{Type $s=r$, $(\bar s,\bar t)=(3,0)$}: 1 class; moves C, S; moduli --/--}\\
\parbox[t]{9.6cm}{\raggedright **} & \parbox[t]{5.2cm}{\raggedright --}\\[1pt]
\midrule
\multicolumn{2}{l}{\textbf{Type $s=r$, $(\bar s,\bar t)=(3,1)$}: 1 class; moves C, S; moduli 2/2}\\
\parbox[t]{9.6cm}{\raggedright 11} & \parbox[t]{5.2cm}{\raggedright --}\\[1pt]
\midrule
\multicolumn{2}{l}{\textbf{Type $s=r$, $(\bar s,\bar t)=(3,2)$}: 3 classes; moves C, S; moduli 4/4}\\
\parbox[t]{9.6cm}{\raggedright 11} & \parbox[t]{5.2cm}{\raggedright $I_1=\{1\}$}\\[1pt]
\parbox[t]{9.6cm}{\raggedright 13, 31\,S} & \parbox[t]{5.2cm}{\raggedright $I_1=\{1,3\}$}\\[1pt]
\parbox[t]{9.6cm}{\raggedright 33} & \parbox[t]{5.2cm}{\raggedright $I_1=\{3\}$}\\[1pt]
\midrule
\multicolumn{2}{l}{\textbf{Type $s=r$, $(\bar s,\bar t)=(3,3)$}: 6 classes; moves C, S; moduli 8/8}\\
\parbox[t]{9.6cm}{\raggedright 11, 55\,C} & \parbox[t]{5.2cm}{\raggedright $I_1=\{1,5\}$; $I_+=\{2\}$}\\[1pt]
\parbox[t]{9.6cm}{\raggedright 13, 31\,S, 57\,C, 75\,SC} & \parbox[t]{5.2cm}{\raggedright $I_1=\{1,3,5,7\}$; $I_+=\{4\}$}\\[1pt]
\parbox[t]{9.6cm}{\raggedright 15, 51\,C} & \parbox[t]{5.2cm}{\raggedright $I_1=\{1,5\}$; $I_+=\{6\}$}\\[1pt]
\parbox[t]{9.6cm}{\raggedright 17, 35\,SC, 53\,C, 71\,S} & \parbox[t]{5.2cm}{\raggedright $I_1=\{1,3,5,7\}$; $I_+=\{0\}$}\\[1pt]
\parbox[t]{9.6cm}{\raggedright 33, 77\,C} & \parbox[t]{5.2cm}{\raggedright $I_1=\{3,7\}$; $I_+=\{6\}$}\\[1pt]
\parbox[t]{9.6cm}{\raggedright 37, 73\,C} & \parbox[t]{5.2cm}{\raggedright $I_1=\{3,7\}$; $I_+=\{2\}$}\\[1pt]
\midrule
\bottomrule
\end{longtable}}

{\small
\begin{longtable}{p{8.2cm} p{4.5cm} c}
\caption{Classes for $n=4$ and $n=8$ (pairs with $a\le b$), with the values of $Q$ on vectors primitive modulo the radical, and $\rho(Q)$.}\label{tab:small}\\
\toprule
Pairs $(a,b)$ & Values & $\rho$\\
\midrule\endfirsthead
\toprule Pairs $(a,b)$ & Values & $\rho$\\\midrule\endhead
\multicolumn{3}{l}{\textbf{$n=4$: 7 classes}}\\
\parbox[t]{8cm}{\raggedright\scriptsize (0,0)} & $\{\}$ & 3\\
\parbox[t]{8cm}{\raggedright\scriptsize (0,1)} & $\{1\}$ & 2\\
\parbox[t]{8cm}{\raggedright\scriptsize (0,2),(2,2)} & $\{2\}$ & 2\\
\parbox[t]{8cm}{\raggedright\scriptsize (0,3)} & $\{3\}$ & 2\\
\parbox[t]{8cm}{\raggedright\scriptsize (1,1),(1,3)} & $\{0,1,2,3\}$ & 0\\
\parbox[t]{8cm}{\raggedright\scriptsize (1,2),(2,3)} & $\{1,2,3\}$ & 1\\
\parbox[t]{8cm}{\raggedright\scriptsize (3,3)} & $\{1,2,3\}$ & 0\\
\multicolumn{3}{l}{\textbf{$n=8$: 16 classes}}\\
\parbox[t]{8cm}{\raggedright\scriptsize (0,0)} & $\{\}$ & 3\\
\parbox[t]{8cm}{\raggedright\scriptsize (0,1)} & $\{1\}$ & 2\\
\parbox[t]{8cm}{\raggedright\scriptsize (0,2)} & $\{2\}$ & 2\\
\parbox[t]{8cm}{\raggedright\scriptsize (0,3)} & $\{3\}$ & 2\\
\parbox[t]{8cm}{\raggedright\scriptsize (0,4),(4,4)} & $\{4\}$ & 2\\
\parbox[t]{8cm}{\raggedright\scriptsize (0,5)} & $\{5\}$ & 2\\
\parbox[t]{8cm}{\raggedright\scriptsize (0,6)} & $\{6\}$ & 2\\
\parbox[t]{8cm}{\raggedright\scriptsize (0,7)} & $\{7\}$ & 2\\
\parbox[t]{8cm}{\raggedright\scriptsize (1,1),(1,3),(1,5),(1,7),(3,5),(5,5),(5,7)} & $\{0,1,2,3,4,5,6,7\}$ & 0\\
\parbox[t]{8cm}{\raggedright\scriptsize (1,2),(1,6),(2,7),(3,6)} & $\{0,1,2,3,4,6,7\}$ & 0\\
\parbox[t]{8cm}{\raggedright\scriptsize (1,4),(4,5)} & $\{0,1,4,5\}$ & 1\\
\parbox[t]{8cm}{\raggedright\scriptsize (2,2),(2,6),(6,6)} & $\{0,2,4,6\}$ & 0\\
\parbox[t]{8cm}{\raggedright\scriptsize (2,3),(2,5),(5,6),(6,7)} & $\{0,2,3,4,5,6,7\}$ & 0\\
\parbox[t]{8cm}{\raggedright\scriptsize (2,4),(4,6)} & $\{2,4,6\}$ & 1\\
\parbox[t]{8cm}{\raggedright\scriptsize (3,3),(3,7),(7,7)} & $\{2,3,5,6,7\}$ & 0\\
\parbox[t]{8cm}{\raggedright\scriptsize (3,4),(4,7)} & $\{0,3,4,7\}$ & 1\\
\bottomrule
\end{longtable}}

\end{document}